\documentclass[11pt]{amsart}
\usepackage[margin=1in]{geometry}
\usepackage{amsmath,amssymb,amsthm,mathtools}
\usepackage{enumitem}
\usepackage[colorlinks=true,linkcolor=blue,citecolor=blue]{hyperref}

\newtheorem{theorem}{Theorem}[section]
\newtheorem{lemma}[theorem]{Lemma}
\newtheorem{proposition}[theorem]{Proposition}
\newtheorem{corollary}[theorem]{Corollary}
\newtheorem{mainthm}{Theorem}

\theoremstyle{definition}
\newtheorem{definition}[theorem]{Definition}
\newtheorem{example}[theorem]{Example}
\newtheorem{problem}[theorem]{Problem}
\theoremstyle{remark}
\newtheorem{remark}[theorem]{Remark}

\newcommand{\R}{\mathbb{R}}
\newcommand{\N}{\mathbb{N}}
\newcommand{\eps}{\varepsilon}
\newcommand{\ru}{\mathrm{ru}}

\newcommand{\Lloc}{L^1_{\mathrm{loc}}[0,1)}

\begin{document}

\title[Pre-Riesz-valued vector metrics II]{Vector metrics with values in pre-Riesz spaces II:\\ operator and nonlinear contractions,\\ and the limits of scalarisation}

\author{C\"uneyt \c{C}ev\.{\i}k}
\address{Department of Mathematics, Faculty of Science, Gazi University, Ankara, Turkey}
\email{ccevik@gazi.edu.tr}


\begin{abstract}
We study fixed point theorems in vector metric spaces with values in an Archimedean pre-Riesz space $E$, the setting developed in Part~I. For contractions $d(Tx,Ty)\le A\,d(x,y)$ with a positive operator $A$ we separate two regimes. If the orbit is dominated by a single $u$ with $Au\le qu$, $q<1$, the problem is scalar. It then reduces to the Diaz--Margolis alternative for an extended metric, and to Banach's principle when $u$ is an order unit. If instead the orbit is order summable and $A$ is $\sigma$-order continuous, we obtain a fixed point theorem that uses neither a norm nor a lattice structure. A $C^1[0,1)$-valued example shows that this regime does not reduce to extended metrics of this kind. The same method gives operator versions of the theorems of Berinde on almost contractions and of \'Ciri\'c on quasi-contractions, the latter with the classical error estimate.

We extend both regimes to coupled conditions with operator coefficients and to $k$-step recursions of Pre\v{s}i\'c type. This includes \'Ciri\'c--Pre\v{s}i\'c conditions $d(f(x_1,\dots,x_k),f(x_2,\dots,x_{k+1}))\le\Phi(d(x_1,x_2),\dots,d(x_k,x_{k+1}))$ with monotone nonlinear controls $\Phi$. For controls of maximum type, a block lemma reduces orbit estimates to the iterates of a single map and avoids spectral considerations. For scalar constants, in particular for the vector-lattice condition $\lambda\bigvee_id(x_i,x_{i+1})$, the condition reduces to the classical \'Ciri\'c--Pre\v{s}i\'c condition for an extended scalar metric. Operator and nonlinear controls go beyond this reduction, and we give a recursion whose nonlinear control is not dominated by any operator control with order summable orbits.
\end{abstract}

\maketitle

\section{Introduction}\label{sec:intro}

Distances with values in ordered vector spaces have a long tradition; Kantorovich's $K$-metric spaces and their contraction principles are surveyed by Zabrejko \cite{Zab97}. Perov \cite{Per64} considered $\R^n$-valued metrics and contractions $d(Tx,Ty)\le A\,d(x,y)$ with a matrix $A$ of spectral radius less than $1$. For vector metric spaces \cite{CA09}, fixed point theorems of Banach, Pre\v{s}i\'c, \'Ciri\'c--Pre\v{s}i\'c and coupled type, and quasi- and almost contractions, were obtained in \cite{AC11,OC21a,OC21b,OC23,CO24}, with values in vector lattices and mostly for ordered vector metric spaces. The contraction conditions in \cite{AC11,OC21a,OC21b,OC23} use scalar constants, and \cite{CO24} treats coupled conditions for further classes of functions.

That vector-valued conditions with scalar constants reduce to scalar metrics is a recurring observation in fixed point theory. For cone metric spaces in the sense of Huang and Zhang \cite{HZ07} it was established in \cite{Du10,Kha10,KRR11} by nonlinear scalarisations, norms and Minkowski functionals. In the order-theoretic setting of \cite{CA09} the cone need not have interior points, so the reduction leads to an extended metric, and to the Diaz--Margolis alternative rather than Banach's principle when the dominating element $u$ is not an order unit (Remark~\ref{b:rem:DM}); we make it precise here. The gauge $\rho_u(x,y)=\inf\{c\ge0:d(x,y)\le cu\}$ of Lemma~\ref{b:lem:rho} is monotone, positively homogeneous and subadditive in $d$. By a \emph{scalarisation} we always mean the passage from $d$ to such a gauge. A condition built from sums and maxima of distances with scalar coefficients, such as the Pre\v{s}i\'c, \'Ciri\'c--Pre\v{s}i\'c, quasi- and almost contractions of \cite{OC21a,OC21b,OC23}, then becomes the corresponding classical condition for the extended metric $\rho_u$.

Such results belong to the scalar regime of Proposition~\ref{e:prop:scalar} and Remark~\ref{c:rem:coupled-scalar}; genuinely vector-valued behaviour needs operator or nonlinear controls. The counterparts with such controls are Theorem~\ref{c:thm:coupled} for coupled conditions, Theorem~\ref{c:thm:presic} for Pre\v{s}i\'c recursions, Theorem~\ref{e:thm:maxtype} for \'Ciri\'c--Pre\v{s}i\'c conditions, Theorem~\ref{b:thm:almost} for almost contractions and Theorem~\ref{b:thm:quasi} for quasi-contractions. For cone metrics with values in a Banach space, quasi-contractions with operators of spectral radius less than one were studied by Cvetkovi\'c and Rako\v{c}evi\'c \cite{CR14}; our results use neither a norm nor a spectral radius. Part~I \cite{VC1} develops vector metrics with values in pre-Riesz spaces and their transfer to vector lattice covers.

This paper asks which contraction conditions carry genuinely vector-valued information and which are scalar in disguise, for linear and nonlinear controls.

We now state the main results.

\begin{mainthm}[Theorem~\ref{b:thm:tame}, Corollary~\ref{b:cor:banach-red}]\label{thmA}
Let $X$ be complete, let $A$ be a positive linear operator on $E$, and let $T\colon X\to X$ satisfy $d(Tx,Ty)\le A\,d(x,y)$ for all $x,y\in X$. If $d(x_0,Tx_0)\le u$ for some $u$ with $Au\le qu$, $q<1$, then $T$ is a $q$-contraction for the extended scalar metric $\rho_u$, and $(T^nx_0)$ converges to a fixed point by the Diaz--Margolis alternative. If $u$ is an order unit, or $\dim E<\infty$ and $r(A)<1$, Banach's principle suffices.
\end{mainthm}

The second regime is governed by order summability.

\begin{mainthm}[Theorem~\ref{b:thm:summable}, Proposition~\ref{b:prop:notreducible}]\label{thmB}
Let $X$, $T$ and $A$ be as in Theorem~\ref{thmA}. Suppose that $A$ is $\sigma$-order continuous and that the partial sums of $\sum_kA^kd(x_0,Tx_0)$ have a supremum in $E$. Then $(T^nx_0)$ converges to a fixed point $x^*$ of $T$, and
\[
d(T^nx_0,x^*)\le\sum_{k\ge n}A^kd(x_0,Tx_0)\qquad(n\ge 0).
\] For a $C^1[0,1)$-valued vector metric on $\Lloc$, this applies to a natural affine map, to which Theorem~\ref{thmA} applies only when the initial point is already the fixed point.
\end{mainthm}

The orbit estimates behind Theorem~\ref{thmB} also give operator versions of the theorems of Berinde and \'Ciri\'c on almost contractions and quasi-contractions (Theorems~\ref{b:thm:almost} and \ref{b:thm:quasi}). Both regimes extend to coupled conditions and to recursions of Pre\v{s}i\'c type.

\begin{mainthm}[Section~\ref{c:sec:coupled-presic}]\label{thmC}
Coupled conditions $d(F(x,y),F(u,v))\le A\,d(x,u)+B\,d(y,v)$ (unordered and mixed monotone) and Pre\v{s}i\'c conditions with operator coefficients are treated through an operator contraction on $X^2$ and through the iterates of a companion operator on $E^k$, respectively. They are scalarisable whenever the coefficients admit a common $u$ with $(\sum_iA_i)u\le qu$; in particular, all scalar-coefficient versions are.
\end{mainthm}

Nonlinear controls are treated in the same spirit.

\begin{mainthm}[Theorems~\ref{e:thm:general}, \ref{e:thm:maxtype}, \ref{e:thm:ordered}, Proposition~\ref{e:prop:scalar}, Examples~\ref{e:ex:vector} and \ref{e:ex:nonlinear}]\label{thmD}
Let $X$ be complete. For monotone, possibly nonlinear controls $\Phi$, the recursion $x_{n+k}=f(x_n,\dots,x_{n+k-1})$ converges to a fixed point of $x\mapsto f(x,\dots,x)$ under an orbit summability condition and continuity of $\Phi$ at $0$; the operator Pre\v{s}i\'c theorem and a vector Matkowski theorem are special cases. For controls of maximum type, $\Phi(v)\le\varphi(w)$ whenever all $v_i\le w$, a block lemma yields the orbit condition from the iterates of $\varphi$ on a single element. If $\varphi=\lambda I$ with $\lambda<1$, the condition implies the classical \'Ciri\'c--Pre\v{s}i\'c condition for $\rho_w$. For a nonlinear recursion in $\Lloc$ with $C^1[0,1)$-valued distances, no scalarisation applies unless the orbit is constant. In $\R^S$ and $L^0(\mu)$ there are recursions with a nonlinear control $\varphi$ that is not dominated by any operator $A$ for which some $u\ne 0$ is $A$-summable.
\end{mainthm}

\section{Preliminaries}\label{sec:prelim}

Throughout, $E$ is an Archimedean pre-Riesz space with cone $E_+$, so that $E$ has a vector lattice cover $(Y,i)$ \cite{vH93,KvG19}; see \cite[Section~2]{VC1}. Recall that a pre-Riesz space is an ordered vector space that embeds bipositively and order densely into a vector lattice, and that $u\in E_+$ is an \emph{order unit} if for every $x\in E$ there is $\lambda\ge 0$ with $-\lambda u\le x\le\lambda u$. An \emph{$E$-valued vector metric} on a set $X$ is a map $d\colon X\times X\to E$ such that, for all $x,y,z\in X$,
\begin{enumerate}[label=\textup{(VM\arabic*)}]
\item $d(x,y)=0$ if and only if $x=y$;
\item $d(x,y)\le d(x,z)+d(y,z)$.
\end{enumerate}
Then $d\ge 0$, $d$ is symmetric and $d(x,y)\le d(x,z)+d(z,y)$ \cite[Lemma~3.2]{VC1}. We use the notions of \cite[Definition~3.3]{VC1}. A sequence \emph{converges in the sequential sense}, $x_n\to x$, if $d(x_n,x)\le a_n$ for some sequence $a_n\downarrow 0$ in $E$. It is \emph{Cauchy} if $d(x_n,x_{n+p})\le a_n$ for all $n,p$ and some $a_n\downarrow 0$, and $X$ is \emph{complete} if every Cauchy sequence converges \cite{CA09}. A sequence converges \emph{relatively uniformly} ($d$-$\ru$) if $d(x_n,x)\le\eps_nu$ for some $u\in E_+$ and $\eps_n\downarrow 0$ in $\R$; it is \emph{$d$-$\ru$-Cauchy} if $d(x_n,x_{n+p})\le\eps_nu$ for all $n,p$ with such $u$ and $\eps_n$, and $X$ is \emph{$d$-$\ru$-complete} if every $d$-$\ru$-Cauchy sequence $d$-$\ru$-converges. For relatively uniform convergence, completeness for sequences and for nets is the same: if $d(x_\lambda,x_\mu)\le u/n$ for all $\lambda,\mu\ge\lambda_n$, where $\lambda_1\le\lambda_2\le\cdots$, then a $d$-$\ru$-limit of the sequence $(x_{\lambda_n})$ is a $d$-$\ru$-limit of the net. Limits are unique, and $d$-$\ru$-convergence implies convergence in the sequential sense \cite[Proposition~3.4]{VC1}. Every complete space is $d$-$\ru$-complete: if $d(x_n,x_{n+p})\le\eps_nu$ for all $n,p$, then $(x_n)$ is Cauchy, since $\eps_nu\downarrow 0$, and if $d(x_m,x)\le b_m\downarrow 0$, then $d(x_n,x)\le\eps_nu+b_m$ for $m\ge n$, and hence $d(x_n,x)\le\eps_nu$. Completeness can be checked in a uniformly dense cover \cite[Theorem~4.6]{VC1}, and $d$-$\ru$-completeness in any cover \cite[Proposition~4.2]{VC1}.

\section{Operator contractions}\label{b:sec:operators}

We consider maps $T\colon X\to X$ satisfying
\begin{equation}\label{b:eq:perov}
d(Tx,Ty)\le A\,d(x,y)\qquad(x,y\in X)
\end{equation}
for a positive linear operator $A\colon E\to E$, i.e.\ $AE_+\subseteq E_+$. For $E=\R^n$ with the standard cone and a matrix $A$ with spectral radius less than $1$, this is Perov's condition \cite{Per64}.

We use the elementary identity $\inf_n(s-c_n)=s-\sup_nc_n$, valid whenever $\sup_nc_n$ exists.

\begin{definition}\label{b:def:ops}
Let $A\colon E\to E$ be linear and positive ($AE_+\subseteq E_+$).
\begin{enumerate}[label=(\alph*)]
\item The operator $A$ is \emph{$\sigma$-order continuous} if $z_n\downarrow 0$ implies $Az_n\downarrow 0$.
\item An element $e\in E_+$ is \emph{$(A,q)$-tame}, where $0\le q<1$, if there is $u\in E_+$ with $e\le u$ and $Au\le qu$.
\item An element $e\in E_+$ is \emph{$A$-summable} if the partial sums $S_N(e)=\sum_{k=0}^NA^ke$ have a supremum $\sigma_A(e)$ in $E$. We then put $S_{-1}(e)=0$ and $\tau_n(e)=\sigma_A(e)-S_{n-1}(e)$ for $n\ge 0$.
\end{enumerate}
\end{definition}

The tails of an $A$-summable element behave like the tails of a convergent series.

\begin{lemma}\label{b:lem:tails}
Let $e\in E_+$ be $A$-summable. Then:
\begin{enumerate}[label=\textup{(\roman*)}]
\item $\tau_n(e)\downarrow 0$;
\item $A^ne\le S_{n+p}(e)-S_{n-1}(e)\le\tau_n(e)$ for all $n,p\ge 0$;
\item if $A$ is $\sigma$-order continuous, then $A\sigma_A(e)=\sigma_A(e)-e$ and $A\tau_n(e)=\tau_{n+1}(e)$.
\end{enumerate}
\end{lemma}

\begin{proof}
(i) The sequence $(\tau_n)$ is decreasing because $S_n\ge S_{n-1}$, and $\inf_n\tau_n=\sigma_A(e)-\sup_nS_{n-1}=0$. (ii) is clear since all terms $A^ke$ are positive. (iii) Since $\sigma_A(e)-S_N\downarrow 0$, the $\sigma$-order continuity of $A$ gives $A\sigma_A(e)-AS_N\downarrow 0$, that is, $A\sigma_A(e)=\sup_NAS_N=\sup_N(S_{N+1}-e)=\sigma_A(e)-e$. Hence $A\tau_n=A\sigma_A(e)-AS_{n-1}=\sigma_A(e)-e-(S_n-e)=\tau_{n+1}$.
\end{proof}

We first treat orbits that are dominated by a single element; this is the scalar regime.

\begin{definition}\label{b:def:rho}
For $u\in E_+$ and $x,y\in X$ let $\rho_u(x,y)=\inf\{c\ge 0:d(x,y)\le cu\}\in[0,\infty]$, with $\inf\emptyset=\infty$.
\end{definition}

The gauge $\rho_u$ is an extended metric that describes relatively uniform convergence with respect to $u$.

\begin{lemma}\label{b:lem:rho}
Let $E$ be Archimedean and $u\in E_+$.
\begin{enumerate}[label=\textup{(\roman*)}]
\item $\rho_u$ is an extended metric on $X$, and $d(x,y)\le\rho_u(x,y)u$ whenever $\rho_u(x,y)<\infty$.
\item $\rho_u(x_\lambda,x)\to 0$ if and only if for every $\eps>0$ eventually $d(x_\lambda,x)\le\eps u$.
\item If $X$ is $d$-$\mathrm{ru}$-complete, then $(X,\rho_u)$ is complete.
\end{enumerate}
\end{lemma}

\begin{proof}
(i) If $\rho_u(x,y)<\infty$, then $d(x,y)-\rho_u(x,y)u\le\eps u$ for every $\eps>0$, hence $d(x,y)\le\rho_u(x,y)u$ by the Archimedean property. In particular, $\rho_u(x,y)=0$ forces $d(x,y)=0$ and $x=y$. Symmetry is clear, and the triangle inequality follows from $d(x,y)\le d(x,z)+d(z,y)$. (ii) is immediate from (i).

(iii) Let $(x_n)$ be $\rho_u$-Cauchy. For $\eps>0$ choose $N$ with $\rho_u(x_n,x_m)<\eps$ for $n,m\ge N$; then $d(x_n,x_m)\le\eps u$. So $(x_n)$ is $d$-$\mathrm{ru}$-Cauchy and converges in $d$-$\mathrm{ru}$ to some $x$: for some $u'\in E_+$ and every $\delta>0$ eventually $d(x_m,x)\le\delta u'$. For fixed $n\ge N$ and large $m$, $d(x_n,x)\le d(x_n,x_m)+d(x_m,x)\le\eps u+\delta u'$. As $\delta>0$ is arbitrary, $d(x_n,x)\le\eps u$, so $\rho_u(x_n,x)\le\eps$.
\end{proof}

For tame orbits the fixed point problem is scalar.

\begin{theorem}\label{b:thm:tame}
Let $E$ be Archimedean, let $X$ be $d$-$\mathrm{ru}$-complete, and let $T\colon X\to X$ satisfy \eqref{b:eq:perov} with $A$ positive. Let $x_0\in X$ be such that $d(x_0,Tx_0)$ is $(A,q)$-tame with witness $u$. Then $x_n=T^nx_0$ converges in $d$-$\mathrm{ru}$ to a fixed point $x^*$ of $T$, and
\[
d(x_n,x^*)\le\frac{q^n}{1-q}\,u\qquad(n\ge 0).
\]
If $y$ is a fixed point of $T$ such that $d(x^*,y)$ is $(A,q')$-tame for some $q'<1$, then $y=x^*$.
\end{theorem}

\begin{proof}
If $\rho_u(x,y)<\infty$, then by Lemma~\ref{b:lem:rho}(i) and positivity of $A$,
\[
d(Tx,Ty)\le A\,d(x,y)\le\rho_u(x,y)\,Au\le q\rho_u(x,y)\,u,
\]
so $\rho_u(Tx,Ty)\le q\rho_u(x,y)$. Since $\rho_u(x_0,x_1)\le 1$, we get $\rho_u(x_n,x_{n+1})\le q^n$ and $\rho_u(x_n,x_{n+p})\le q^n/(1-q)$. By Lemma~\ref{b:lem:rho}(iii) there is $x^*$ with $\rho_u(x_n,x^*)\to 0$, and letting $p\to\infty$ gives $\rho_u(x_n,x^*)\le q^n/(1-q)$, which is the stated estimate by Lemma~\ref{b:lem:rho}(i). Then $\rho_u(Tx^*,x_{n+1})\le q\rho_u(x^*,x_n)\to 0$, so $Tx^*=x^*$ by uniqueness of limits in $(X,\rho_u)$. If $y=Ty$ and $d(x^*,y)\le v$ with $Av\le q'v$, the same computation for $\rho_v$ gives $\rho_v(x^*,y)\le q'\rho_v(x^*,y)$ and $\rho_v(x^*,y)\le 1$, so $\rho_v(x^*,y)=0$ and $y=x^*$.
\end{proof}

\begin{remark}\label{b:rem:DM}
The proof shows that Theorem~\ref{b:thm:tame} is the Diaz--Margolis fixed point alternative \cite{DM68} applied to the complete extended metric space $(X,\rho_u)$: for a $q$-contraction of such a space and every point $x$, either $\rho_u(T^nx,T^{n+1}x)=\infty$ for all $n$, or $(T^nx)$ converges to a fixed point. No vector-valued information beyond the single element $u$ is used.
\end{remark}

If $u$ is an order unit, the extended metric is finite, and the reduction is to Banach's principle itself.

\begin{corollary}\label{b:cor:banach-red}
Let $E$ be Archimedean with an order unit $u$ such that $Au\le qu$ for some $q<1$. Then $\rho_u$ is a finite metric, $(X,\rho_u)$ is complete if and only if $X$ is $d$-$\mathrm{ru}$-complete, and every $T$ satisfying \eqref{b:eq:perov} is a Banach $q$-contraction of $(X,\rho_u)$. This applies in particular when $E$ is finite-dimensional with a closed generating cone and the spectral radius satisfies $r(A)<1$.
\end{corollary}

\begin{proof}
Since $u$ is an order unit, $\rho_u$ is finite, and every $u'\in E_+$ satisfies $u'\le cu$, so $d$-$\mathrm{ru}$ convergence and $\rho_u$-convergence coincide; completeness is Lemma~\ref{b:lem:rho}(iii) together with this observation. The contraction property is the first display in the proof of Theorem~\ref{b:thm:tame}.

In the finite-dimensional case, choose $q\in(r(A),1)$ and an interior point $e_0$ of $E_+$. The series $u=\sum_{n\ge 0}q^{-n}A^ne_0$ converges in norm, $u\ge e_0$ is an interior point (hence an order unit), and $Au=q(u-e_0)\le qu$.
\end{proof}

Corollary~\ref{b:cor:banach-red} shows that Perov's theorem, even for arbitrary closed generating cones in place of $\R^n_+$, is Banach's principle for an adapted norm. Moreover, $d$-$\mathrm{ru}$-completeness of $X$ may be checked in any vector lattice cover of $E$ by \cite[Proposition~4.2]{VC1}.

We now turn to the second regime, in which the orbit is order summable.

\begin{theorem}\label{b:thm:summable}
Let $E$ be an ordered vector space, $(X,d,E)$ a vector metric space that is complete in the sequential sense, $A\colon E\to E$ positive, linear and $\sigma$-order continuous, and $T\colon X\to X$ satisfying \eqref{b:eq:perov}. Let $x_0\in X$ be such that $e_0=d(x_0,Tx_0)$ is $A$-summable. Then:
\begin{enumerate}[label=\textup{(\roman*)}]
\item $x_n=T^nx_0$ converges in the sequential sense to a fixed point $x^*$ of $T$;
\item $d(x_n,x^*)\le\tau_n(e_0)=\sum_{k\ge n}A^ke_0$ \textup{(}the supremum of the partial sums\textup{)} for all $n$;
\item if $y$ is a fixed point of $T$ and $d(x^*,y)$ is $A$-summable, then $y=x^*$.
\end{enumerate}
In particular, if every element of $E_+$ is $A$-summable, then $T$ has exactly one fixed point.
\end{theorem}

\begin{proof}
By induction and positivity of $A$, $d(x_k,x_{k+1})\le A\,d(x_{k-1},x_k)\le\dots\le A^ke_0$. By the triangle inequality and Lemma~\ref{b:lem:tails}(ii),
\[
d(x_n,x_{n+p})\le\sum_{k=n}^{n+p-1}A^ke_0\le\tau_n(e_0),
\]
and $\tau_n(e_0)\downarrow 0$ by Lemma~\ref{b:lem:tails}(i). So $(x_n)$ is Cauchy and converges to some $x^*$, with $d(x_n,x^*)\le b_n$ for a sequence $b_n\downarrow 0$. For $m\ge n$,
\[
d(x_n,x^*)\le d(x_n,x_m)+d(x_m,x^*)\le\tau_n(e_0)+b_m,
\]
so $d(x_n,x^*)-\tau_n(e_0)$ is a lower bound of $(b_m)_{m\ge n}$ and hence $\le 0$. This proves (ii). Next,
\[
d(Tx^*,x_{n+1})=d(Tx^*,Tx_n)\le A\,d(x^*,x_n)\le A\tau_n(e_0)=\tau_{n+1}(e_0)
\]
by Lemma~\ref{b:lem:tails}(iii), so $x_{n+1}\to Tx^*$. Since also $x_{n+1}\to x^*$ and limits are unique, $Tx^*=x^*$.

(iii) Let $e=d(x^*,y)$. Then $e=d(Tx^*,Ty)\le Ae$, and by induction and positivity $e\le A^ne\le\tau_n(e)$ for all $n$. As $\tau_n(e)\downarrow 0$, $e\le 0$, so $e=0$ and $y=x^*$. Note that (iii) does not use $\sigma$-order continuity.
\end{proof}

Theorem~\ref{b:thm:summable} is an order-theoretic, orbit-wise version of the operator contraction principle of Perov and of Kantorovich-type $K$-metric spaces \cite{Per64,Zab97}. Instead of a spectral radius condition or a norm convergent Neumann series, it uses only the $\sigma$-order continuity of $A$ and the $A$-summability of the single element $e_0$.

\begin{remark}\label{b:rem:orbital}
The $\sigma$-order continuity of $A$ is used only to show $x_{n+1}\to Tx^*$. It may be replaced by sequential continuity of $T$ along the orbit: if $x_n\to x^*$ implies $Tx_n\to Tx^*$, then (i) holds without any continuity assumption on $A$.
\end{remark}

The following example shows that the continuity assumption on $A$ in Theorem~\ref{b:thm:summable} cannot simply be omitted.

\begin{example}[$\sigma$-order continuity cannot be dropped]\label{b:ex:sigma}
Let $E=c$, the convergent sequences with the pointwise order, indexed by $\N_0$, and $\delta_k$ the unit vectors. Let $Lx=(\lim_ix(i))\mathbf 1$ and $(Sx)(0)=0$, $(Sx)(i)=x(i-1)$. Then $A=L+S$ is positive, but $L$, and hence $A$, is not $\sigma$-order continuous: $\mathbf 1_{[n,\infty)}\downarrow 0$ while $L\mathbf 1_{[n,\infty)}=\mathbf 1$.

Let $X=\{p_0,p_1,\dots\}\cup\{\xi,\eta\}$, arranged on a line in this order, with the path metric given by the consecutive distances $d(p_n,p_{n+1})=\delta_n$ and $d(\xi,\eta)=\mathbf 1$. Thus
\[
d(p_n,p_m)=\mathbf 1_{[n,m)},\quad d(p_n,\xi)=\mathbf 1_{[n,\infty)},\quad d(p_n,\eta)=\mathbf 1_{[n,\infty)}+\mathbf 1,\quad d(\xi,\eta)=\mathbf 1 .
\]
Sums along a line satisfy (VM1) and (VM2), so this is a $c$-valued vector metric, and $X$ is complete. A Cauchy sequence that is not eventually constant must eventually avoid $\eta$, since all distances to $\eta$ are $\ge\mathbf 1$. For the same reason each $p_a$ occurs only finitely often: every distance from $p_a$ to another point of $X$ dominates $\delta_a$ or, if $a\ge 1$, $\delta_{a-1}$, so a Cauchy bound $(a_n)$ would dominate one of these for infinitely many $n$ and hence for all $n$. So the sequence eventually consists of points $p_{n_k}$ with $n_k\to\infty$, possibly interspersed with $\xi$, and converges to $\xi$.

Define $Tp_n=p_{n+1}$, $T\xi=\eta$, $T\eta=\xi$. Since $L$ vanishes on finitely supported sequences and maps $\mathbf 1_{[n,\infty)}$ to $\mathbf 1$, one checks $d(Tx,Ty)\le A\,d(x,y)$ for all pairs:
\begin{itemize}
\item for $(p_n,p_m)$ there is equality, $\mathbf 1_{[n+1,m+1)}=S\mathbf 1_{[n,m)}$;
\item for $(p_n,\xi)$ there is equality, $\mathbf 1_{[n+1,\infty)}+\mathbf 1=A\mathbf 1_{[n,\infty)}$;
\item for $(p_n,\eta)$ we have $\mathbf 1_{[n+1,\infty)}\le A(\mathbf 1_{[n,\infty)}+\mathbf 1)$;
\item for $(\xi,\eta)$ we have $\mathbf 1\le A\mathbf 1$.
\end{itemize}
The orbit of $x_0=p_0$ has $e_0=d(p_0,p_1)=\delta_0$, $A^k\delta_0=\delta_k$, so $e_0$ is $A$-summable with $\sigma_A(e_0)=\mathbf 1$ and $\tau_n(e_0)=\mathbf 1_{[n,\infty)}$. Hence all hypotheses of Theorem~\ref{b:thm:summable} hold except $\sigma$-order continuity. Indeed, $T^nx_0=p_n\to\xi$ with $d(p_n,\xi)=\tau_n(e_0)$, but $T\xi=\eta\ne\xi$, and $T$ has no fixed point at all. The proof of Theorem~\ref{b:thm:summable} breaks down exactly at $A\tau_n(e_0)=\mathbf 1+\mathbf 1_{[n+1,\infty)}$, which does not decrease to $0$.
\end{example}

The simplest case is that of a scalar constant.

\begin{corollary}[Banach's principle]\label{b:cor:banach}
Let $E$ be Archimedean, let $(X,d,E)$ be complete in the sequential sense, and let $T\colon X\to X$ satisfy $d(Tx,Ty)\le q\,d(x,y)$ for all $x,y\in X$ and some $q\in[0,1)$. Then $T$ has a unique fixed point $x^*$, and $d(T^nx_0,x^*)\le\frac{q^n}{1-q}d(x_0,Tx_0)$ for every $x_0$.
\end{corollary}

\begin{proof}
Take $A=qI$, which is trivially $\sigma$-order continuous. For $e\in E_+$ put $\sigma=e/(1-q)$; then $S_N(e)=(1-q^{N+1})\sigma\le\sigma$. If $b\ge S_N(e)$ for all $N$, then for every $m$ choose $N$ with $q^{N+1}\le 1/m$ to get $m(\sigma-b)\le mq^{N+1}\sigma\le\sigma$; hence $\sigma\le b$ by the Archimedean property. So $\sigma_A(e)=\sigma$ and $\tau_n(e)=q^n\sigma$. Apply Theorem~\ref{b:thm:summable}.
\end{proof}

Corollary~\ref{b:cor:banach} extends the vector-lattice version of Banach's principle (cf.~\cite{CA09,AC11}) to pre-Riesz-valued vector metrics, and by \cite[Theorem~4.6]{VC1} completeness may be verified in a uniformly dense vector lattice cover.

\begin{corollary}[Perov's theorem for closed cones]\label{b:cor:perov}
Let $E$ be finite-dimensional with a closed generating cone, $A$ positive with $r(A)<1$, and $(X,d,E)$ complete in the sequential sense. Then every $T$ satisfying \eqref{b:eq:perov} has a unique fixed point, and $d(T^nx_0,x^*)\le\sum_{k\ge n}A^kd(x_0,Tx_0)$.
\end{corollary}

\begin{proof}
For $e\in E_+$, the Neumann series $s=\sum_kA^ke$ converges in norm. Since $E_+$ is closed, $s-S_N=\sum_{k>N}A^ke\in E_+$, and every upper bound $b$ of $(S_N)$ satisfies $b-s=\lim(b-S_N)\in E_+$; so $s=\sigma_A(e)$. If $z_n\downarrow 0$, then $(z_n)$ lies in the compact order interval $[0,z_1]$, every cluster point $z$ satisfies $0\le z\le z_n$ for all $n$, hence $z=0$, and so $z_n\to 0$ in norm. Then $Az_n$ decreases and tends to $0$ in norm, and every lower bound $h$ of $(Az_n)$ satisfies $h\le 0$ because $E_+$ is closed. So $A$ is $\sigma$-order continuous, and Theorem~\ref{b:thm:summable} applies.
\end{proof}

By Corollary~\ref{b:cor:banach-red}, Corollary~\ref{b:cor:perov} can also be derived from Banach's principle. The $C^1[0,1)$-valued example that follows shows that Theorem~\ref{b:thm:summable} reaches beyond such reductions.

Let $E=C^1[0,1)$, the continuously differentiable functions on $[0,1)$, with the pointwise order, so that $E_+=\{f\in E:f\ge 0\}$.

\begin{lemma}\label{b:lem:E}
The space $E$ is an Archimedean pre-Riesz space that is not a vector lattice and has no order unit.
\end{lemma}

\begin{proof}
The space $E$ is Archimedean as a space of real functions with the pointwise order. It is directed ($E=E_+-E_+$), since $\pm f\le\sqrt{f^2+1}\in E$; hence it is pre-Riesz. Let $x(t)=t-\tfrac12$. Every upper bound of $\{x,-x\}$ in $E$ is $\ge|x|$, and $\sqrt{x^2+\delta^2}\in E$ is an upper bound for each $\delta>0$; so a supremum $s$ would satisfy $|x|\le s\le\sqrt{x^2+\delta^2}$ for all $\delta$, i.e.\ $s=|x|\notin E$. Finally, for $u\in E_+$ the function $f=(1+u)/(1-t)\in E$ is not dominated by any $cu$: $f\le cu$ would give $1+u(t)\le c(1-t)u(t)$, impossible when $c(1-t)<1$.
\end{proof}

Decreasing sequences in $E$ can be handled pointwise on a dense set.

\begin{lemma}\label{b:lem:decr}
Let $(z_n)$ be a decreasing sequence in $E_+$ and $g(t)=\inf_nz_n(t)$. Then $z_n\downarrow 0$ in $E$ if and only if $\{t:g(t)=0\}$ is dense in $[0,1)$. In that case $\{g=0\}$ is a dense $G_\delta$ set. If $(s_n)$ is increasing in $E$ with pointwise supremum $s\in E$, then $s=\sup_Es_n$.
\end{lemma}

\begin{proof}
If $\{g=0\}$ is dense and $h\in E$ is a lower bound, then $h\le g$, so $h\le 0$ on a dense set and $h\le 0$ by continuity. Conversely, let $z_n\downarrow 0$ and $\eps>0$. The set $\{g<\eps\}$ is open because $g$ is upper semicontinuous. If it missed an open interval $I$, then a $C^1$ bump $h$ with $0\le h\le\eps$, $h\neq 0$, supported in $I$ would be a positive lower bound of $(z_n)$. Hence $\{g<\eps\}$ is dense and open, and $\{g=0\}=\bigcap_k\{g<1/k\}$ is a dense $G_\delta$ by Baire's theorem. The last statement is trivial: an upper bound in $E$ is a pointwise upper bound.
\end{proof}

The operator of the example is multiplication by the variable.

\begin{lemma}\label{b:lem:A}
The operator $(Af)(t)=tf(t)$ on $E$ is positive and $\sigma$-order continuous. Every $e\in E_+$ is $A$-summable, with
\[
\sigma_A(e)(t)=\frac{e(t)}{1-t},\qquad\tau_n(e)(t)=\frac{t^ne(t)}{1-t}.
\]
\end{lemma}

\begin{proof}
Positivity is clear. If $z_n\downarrow 0$, then, by Lemma~\ref{b:lem:decr}, $\inf_nz_n=0$ on a dense set, hence $\inf_ntz_n(t)=0$ there, and $Az_n\downarrow 0$. The partial sums $S_N(e)=e\,(1-t^{N+1})/(1-t)$ increase pointwise to $e/(1-t)\in E$, which is their supremum by Lemma~\ref{b:lem:decr}.
\end{proof}

Let $X=\Lloc$, the space of (classes of) functions integrable on $[0,t]$ for every $t<1$, and
\[
d(x,y)(t)=\int_0^t(t-s)\,|x(s)-y(s)|\,ds\qquad(0\le t<1).
\]

\begin{lemma}\label{b:lem:Xd}
The map $d$ is an $E$-valued vector metric on $X$, and $(X,d,E)$ is complete in the sequential sense.
\end{lemma}

\begin{proof}
With $h=|x-y|$, the function $d(x,y)(t)=t\int_0^th-\int_0^tsh(s)\,ds$ is absolutely continuous with a.e.\ derivative $\int_0^th$, which is continuous; hence $d(x,y)\in E$. (VM2) holds pointwise, and $d(x,y)=0$ forces $h=0$ a.e.\ on every $[0,t)$, so (VM1) holds.

Let $(x_n)$ be Cauchy: $d(x_n,x_{n+p})\le a_n$ with $a_n\downarrow 0$ in $E$. By Lemma~\ref{b:lem:decr}, $D=\{t:\inf_na_n(t)=0\}$ is dense in $[0,1)$. Given $t'<1$, pick $t\in D\cap(t',1)$; then
\[
(t-t')\int_0^{t'}|x_n-x_{n+p}|\le d(x_n,x_{n+p})(t)\le a_n(t)\to 0.
\]
So $(x_n)$ is Cauchy in $L^1[0,t']$ for every $t'<1$, and there are $x\in X$ and a subsequence $x_{n_k}\to x$ a.e.\ with $x_n\to x$ in each $L^1[0,t']$. For fixed $n$ and $t$, Fatou's lemma gives $d(x_n,x)(t)\le\liminf_kd(x_n,x_{n_k})(t)\le a_n(t)$. Hence $x_n\to x$ in the sequential sense.
\end{proof}

We can now apply Theorem~\ref{b:thm:summable}.

\begin{theorem}\label{b:thm:example}
Let $\varphi\in X$ and $(Tx)(s)=s\,x(s)+\varphi(s)$. Then $T$ satisfies \eqref{b:eq:perov} with $A$ from Lemma~\ref{b:lem:A}, $T$ has the unique fixed point $x^*=\varphi/(1-s)$, and for every $x_0\in X$
\[
d(T^nx_0,x^*)(t)\le\frac{t^n}{1-t}\,d(x_0,Tx_0)(t)\qquad(0\le t<1,\ n\ge 0).
\]
\end{theorem}

\begin{proof}
For $x,y\in X$ we have $d(Tx,Ty)(t)=\int_0^t(t-s)\,s\,|x(s)-y(s)|\,ds\le t\,d(x,y)(t)$. By Lemmas~\ref{b:lem:A} and \ref{b:lem:Xd}, Theorem~\ref{b:thm:summable} applies to every $x_0$ and gives a unique fixed point together with the estimate. Directly, $T(\varphi/(1-s))=s\varphi/(1-s)+\varphi=\varphi/(1-s)\in X$.
\end{proof}

No scalarisation, that is, no gauge $\rho_u$, explains this convergence.

\begin{proposition}\label{b:prop:notreducible}
In the setting of Theorem~\ref{b:thm:example}:
\begin{enumerate}[label=\textup{(\roman*)}]
\item For $q\in[0,1)$, an element $e\in E_+$ is $(A,q)$-tame if and only if $e$ vanishes on $(q,1)$. Consequently, $d(x_0,Tx_0)$ is $(A,q)$-tame for some $q<1$ if and only if $x_0=x^*$; Theorem~\ref{b:thm:tame} applies to no other initial point, and Corollary~\ref{b:cor:banach-red} does not apply since $E$ has no order unit.
\item Let $u\in E_+$ and $q\in[0,1)$, and suppose $u\ge\eta>0$ on $[c_0,1)$ for some $c_0<1$. Then $T$ is not a $q$-contraction of $(X,\rho_u)$: there are $x,y$ with $0<\rho_u(x,y)<\infty$ and $\rho_u(Tx,Ty)>q\rho_u(x,y)$.
\end{enumerate}
\end{proposition}

\begin{proof}
(i) If $e\le u$ and $Au\le qu$, then $(t-q)u(t)\le 0$, so $u$, and hence $e$, vanishes on $(q,1)$. Conversely, if $e$ vanishes on $(q,1)$, take $u=e$: then $te(t)\le qe(t)$ for all $t$. Now $d(x_0,Tx_0)(t)=\int_0^t(t-s)|\varphi(s)-(1-s)x_0(s)|\,ds$ vanishes for some $t$ close to $1$ only if $\varphi=(1-s)x_0$ a.e.\ on $[0,t)$, and vanishes on $(q,1)$ only if $x_0=x^*$.

(ii) Choose $c$ with $\max\{q,c_0\}<c<1$ and $c'\in(c,1)$, and let $x=\mathbf 1_{[c,c']}$, $y=0$. Then $d(x,y)(t)=0$ for $t\le c$, $d(x,y)(t)>0$ for $t>c$, and $d(x,y)\le\int_0^1(1-s)\mathbf 1_{[c,c']}\,ds=:C$, so $0<\rho_u(x,y)\le C/\eta<\infty$. Since $s\ge c$ on the support of $x$, we have $d(Tx,Ty)(t)=\int_0^t(t-s)s\,x(s)\,ds\ge c\,d(x,y)(t)$, hence $\rho_u(Tx,Ty)\ge c\rho_u(x,y)>q\rho_u(x,y)$.
\end{proof}

\begin{remark}\label{b:rem:ru-orbit}
The orbits of $T$ are nevertheless $d$-$\mathrm{ru}$-Cauchy: with $e_0=d(x_0,Tx_0)$ and $u=e_0/(1-t)^2\in E$ we have $d(x_n,x_{n+p})\le t^ne_0/(1-t)=t^n(1-t)u\le\frac{1}{n+1}u$. Proposition~\ref{b:prop:notreducible}(ii) shows that this cannot be obtained from a contraction argument for $\rho_u$, since this $u$ is bounded below near $1$ whenever $e_0>0$ there. The convergence is explained by the order summability in Theorem~\ref{b:thm:summable}.

Other scalar arguments are available for this particular map. On every interval $[0,t]$ with $t<1$, $T$ is a $t$-contraction for the norm of $L^1[0,t]$, so the fixed point can also be found interval by interval from Banach's principle; the contraction constants tend to $1$ as $t\to 1$. Theorem~\ref{b:thm:summable} treats all intervals at once and gives the estimate in $E$. The same remark applies to Examples~\ref{c:ex:presic} and \ref{e:ex:vector}.
\end{remark}

Berinde's almost contractions, which were introduced as weak contractions in \cite{Ber04}, satisfy the condition $d(Tx,Ty)\le\delta\,d(x,y)+L\,d(y,Tx)$ with constants $\delta\in[0,1)$ and $L\ge 0$; the ordered vectorial version of \cite{OC21b} has the same form. Their operator version follows the pattern of Theorem~\ref{b:thm:summable}.

\begin{theorem}\label{b:thm:almost}
Let $E$ be an ordered vector space, $(X,d,E)$ a vector metric space that is complete in the sequential sense, $A,B\colon E\to E$ positive, linear and $\sigma$-order continuous, and $T\colon X\to X$ with
\begin{equation}\label{b:eq:almost}
d(Tx,Ty)\le A\,d(x,y)+B\,d(y,Tx)\qquad(x,y\in X).
\end{equation}
Let $x_0\in X$ be such that $e_0=d(x_0,Tx_0)$ is $A$-summable. Then $x_n=T^nx_0$ converges in the sequential sense to a fixed point $x^*$ of $T$, and $d(x_n,x^*)\le\tau_n(e_0)$ for all $n$.
\end{theorem}

\begin{proof}
With $x=x_{n-1}$ and $y=x_n$, \eqref{b:eq:almost} gives
\[
d(x_n,x_{n+1})\le A\,d(x_{n-1},x_n)+B\,d(x_n,x_n)=A\,d(x_{n-1},x_n),
\]
hence $d(x_n,x_{n+1})\le A^ne_0$ and $d(x_n,x_{n+p})\le\sum_{k=n}^{n+p-1}A^ke_0\le\tau_n(e_0)$. Since $\tau_n(e_0)\downarrow 0$, the sequence $(x_n)$ is Cauchy and converges to some $x^*$, say $d(x_m,x^*)\le c_m$ with $c_m\downarrow 0$. Then $d(x_n,x^*)\le\tau_n(e_0)+c_{n+p}$ for all $p$, so $d(x_n,x^*)\le\tau_n(e_0)$. With $x=x_n$ and $y=x^*$,
\[
d(x^*,Tx^*)\le d(x^*,x_{n+1})+d(Tx_n,Tx^*)\le\tau_{n+1}(e_0)+A\,\tau_n(e_0)+B\,\tau_{n+1}(e_0).
\]
The right-hand side decreases to $0$ because $\tau_n(e_0)\downarrow 0$ and $A,B$ are $\sigma$-order continuous; hence $d(x^*,Tx^*)=0$.
\end{proof}

\begin{remark}\label{b:rem:almost}
\begin{enumerate}[label=(\alph*)]
\item Fixed points need not be unique: the identity map satisfies \eqref{b:eq:almost} with $A=0$ and $B=I$.
\item For $A=\delta I$ and $B=LI$, the gauge $\rho_u$ turns \eqref{b:eq:almost} into Berinde's condition for $\rho_u$, so this case is scalar. For $B=0$, Theorem~\ref{b:thm:example} and Proposition~\ref{b:prop:notreducible} give operators $A$ to which no gauge $\rho_u$ applies, so Theorem~\ref{b:thm:almost} contains genuinely vector-valued cases.
\item If $X$ carries a partial order, $T$ is order-preserving, $x_0\preceq Tx_0$, \eqref{b:eq:almost} is required only for comparable $x\preceq y$, and every increasing sequence with limit $x^*$ satisfies $x_n\preceq x^*$, the same proof applies; this is the ordered setting of \cite{OC21b}.
\end{enumerate}
\end{remark}

\'Ciri\'c's quasi-contractions \cite{Cir74} of a metric space satisfy
\[
d(Tx,Ty)\le\lambda\max\{d(x,y),d(x,Tx),d(y,Ty),d(x,Ty),d(y,Tx)\}
\]
with a constant $\lambda<1$. In an ordered vector space the maximum can be replaced by common upper bounds, and the orbit estimates of \cite{Cir74} carry over to operators.

\begin{theorem}\label{b:thm:quasi}
Let $E$ be an ordered vector space and $(X,d,E)$ a nonempty vector metric space that is complete in the sequential sense. Let $A\colon E\to E$ be positive, linear and $\sigma$-order continuous, and suppose that every element of $E_+$ is $A$-summable. Let $T\colon X\to X$ be such that, for all $x,y\in X$ and $w\in E_+$,
\begin{equation}\label{b:eq:quasi}
d(x,y),\ d(x,Tx),\ d(y,Ty),\ d(x,Ty),\ d(y,Tx)\le w\quad\text{implies}\quad d(Tx,Ty)\le Aw.
\end{equation}
Then $T$ has a unique fixed point $x^*$, and $d(T^nx_0,x^*)\le\tau_n(d(x_0,Tx_0))$ for all $x_0\in X$ and $n\ge 0$.
\end{theorem}

\begin{proof}
Let $x_n=T^nx_0$ and $e_0=d(x_0,x_1)$. We first show that
\begin{equation}\label{b:eq:diam}
d(x_i,x_j)\le\tau_n(e_0)\qquad\text{for all }n\ge 0\text{ and }i,j\ge n.
\end{equation}
Let $N\ge 1$, and let $w\in E_+$ be a common upper bound of the distances $d(x_i,x_j)$ with $0\le i,j\le N$, for instance their sum. If $1\le i,j\le N$, then the five distances in \eqref{b:eq:quasi} for the points $x_{i-1}$ and $x_{j-1}$ are among them, so $d(x_i,x_j)\le Aw$, and therefore also $d(x_0,x_j)\le e_0+d(x_1,x_j)\le e_0+Aw$. Hence $e_0+Aw$ is again a common upper bound of these distances, and by iteration so is $S_m(e_0)+A^{m+1}w$ for every $m\ge 0$. Since $S_m(e_0)\le\sigma_A(e_0)$ and $A^{m+1}w\le\tau_{m+1}(w)\downarrow 0$, we obtain $d(x_i,x_j)\le\sigma_A(e_0)=\tau_0(e_0)$ for $0\le i,j\le N$. As $N$ is arbitrary, this is \eqref{b:eq:diam} for $n=0$. If \eqref{b:eq:diam} holds for some $n$ and $i,j\ge n+1$, then the five distances for $x_{i-1}$ and $x_{j-1}$ are at most $\tau_n(e_0)$, so $d(x_i,x_j)\le A\tau_n(e_0)=\tau_{n+1}(e_0)$ by Lemma~\ref{b:lem:tails}(iii).

By \eqref{b:eq:diam}, $(x_n)$ is Cauchy, and as in the proof of Theorem~\ref{b:thm:summable} it converges to some $x^*$ with $d(x_n,x^*)\le\tau_n(e_0)$ for all $n$. Let $r=d(x^*,Tx^*)$. The five distances for $x_n$ and $x^*$ are at most $\tau_n(e_0)+r$, since $d(x_n,Tx^*)\le d(x_n,x^*)+r$. Hence
\[
r\le d(x^*,x_{n+1})+d(Tx_n,Tx^*)\le\tau_{n+1}(e_0)+A\bigl(\tau_n(e_0)+r\bigr)=2\tau_{n+1}(e_0)+Ar
\]
for all $n$, so $r\le Ar$. By induction $r\le A^mr\le\tau_m(r)\downarrow 0$, and thus $r=0$. If $y$ is a fixed point and $e=d(x^*,y)$, then the five distances for $x^*$ and $y$ are at most $e$, so $e\le Ae$, and $e=0$ as before.
\end{proof}

The classical case is contained in this theorem.

\begin{remark}\label{b:rem:quasi}
In a vector lattice, \eqref{b:eq:quasi} means that $d(Tx,Ty)\le A\bigl(d(x,y)\vee d(x,Tx)\vee d(y,Ty)\vee d(x,Ty)\vee d(y,Tx)\bigr)$. If $E$ is Archimedean and $A=\lambda I$ with $0\le\lambda<1$, then $\tau_n(e)=\frac{\lambda^n}{1-\lambda}e$ by the proof of Corollary~\ref{b:cor:banach}, and Theorem~\ref{b:thm:quasi} gives \'Ciri\'c's estimate \cite{Cir74}. This case is scalar, since every gauge $\rho_u$ satisfies \'Ciri\'c's condition. Every map with $d(Tx,Ty)\le A\,d(x,y)$ satisfies \eqref{b:eq:quasi}, so the map $T$ of Theorem~\ref{b:thm:example} is an example to which no scalarisation applies.
\end{remark}

\section{Coupled and Pre\v{s}i\'c-type contractions with operator coefficients}\label{c:sec:coupled-presic}

Coupled fixed points were introduced by Bhaskar and Lakshmikantham \cite{BL06} for mixed monotone maps on ordered metric spaces, following Ran--Reurings \cite{RR04} and Nieto--Rodr\'iguez-L\'opez \cite{NR05}. Pre\v{s}i\'c \cite{Pre65} proved convergence of $k$-step recursions $x_{n+k}=f(x_n,\dots,x_{n+k-1})$, and \'Ciri\'c and Pre\v{s}i\'c \cite{CP07} extended this to nonlinear conditions. Both lines were transferred to ordered vector metric spaces with values in vector lattices \cite{OC21a,OC23,CO24}. It was observed in \cite{SKAR13} that many coupled results follow from results for a single map on $X\times X$. Here we give versions with operator coefficients in pre-Riesz-valued spaces, based on Theorem~\ref{b:thm:summable}, and identify the scalarisable regime.

We need two vector metrics on product spaces.

\begin{lemma}\label{c:lem:products}
Let $(X,d)$ be an $E$-valued vector metric space and $k\ge 2$.
\begin{enumerate}[label=\textup{(\roman*)}]
\item $D_\Sigma\bigl((x_i),(y_i)\bigr)=\sum_{i=1}^kd(x_i,y_i)$ is an $E$-valued vector metric on $X^k$.
\item $D_{\mathrm{vec}}\bigl((x_i),(y_i)\bigr)=(d(x_1,y_1),\dots,d(x_k,y_k))$ is an $E^k$-valued vector metric on $X^k$, where $E^k$ carries the product order.
\item A sequence converges (is Cauchy) for $D_\Sigma$ or for $D_{\mathrm{vec}}$ if and only if each coordinate sequence converges (is Cauchy) in $X$. In particular, $(X^k,D_\Sigma)$ and $(X^k,D_{\mathrm{vec}})$ are complete if $X$ is.
\end{enumerate}
\end{lemma}

\begin{proof}
(i) and (ii) are immediate. (iii) Each $d(x^i_n,y^i)$ is dominated by $D_\Sigma$ and is a coordinate of $D_{\mathrm{vec}}$. Conversely, if $d(x^i_n,x^i)\le a^i_n\downarrow 0$ for each $i$, then $\sum_ia^i_n\downarrow 0$ and $(a^1_n,\dots,a^k_n)\downarrow 0$ in $E^k$. The same argument applies to Cauchy sequences.
\end{proof}

A pair $(x,y)\in X^2$ is a \emph{coupled fixed point} of $F\colon X\times X\to X$ if $F(x,y)=x$ and $F(y,x)=y$.

\begin{theorem}\label{c:thm:coupled}
Let $X$ be complete, and let $A,B$ be positive $\sigma$-order continuous operators on $E$ with
\begin{equation}\label{c:eq:coupled}
d\bigl(F(x,y),F(u,v)\bigr)\le A\,d(x,u)+B\,d(y,v)\qquad(x,y,u,v\in X).
\end{equation}
Put $C=A+B$. If for some $(x_0,y_0)$ the element $e_0=d(x_0,F(x_0,y_0))+d(y_0,F(y_0,x_0))$ is $C$-summable, then $x_{n+1}=F(x_n,y_n)$, $y_{n+1}=F(y_n,x_n)$ define sequences converging to a coupled fixed point $(x^*,y^*)$, and
\[
d(x_n,x^*)+d(y_n,y^*)\le\tau_n(e_0)\qquad(n\ge 0).
\]
If $(u,v)$ is a coupled fixed point and $d(x^*,u)+d(y^*,v)$ is $C$-summable, then $(u,v)=(x^*,y^*)$.
\end{theorem}

\begin{proof}
Define $T(x,y)=(F(x,y),F(y,x))$ on $(X^2,D_\Sigma)$. By \eqref{c:eq:coupled},
\[
D_\Sigma\bigl(T(x,y),T(u,v)\bigr)\le A\,d(x,u)+B\,d(y,v)+A\,d(y,v)+B\,d(x,u)=C\,D_\Sigma\bigl((x,y),(u,v)\bigr).
\]
Fixed points of $T$ are exactly coupled fixed points of $F$, and $T^n(x_0,y_0)=(x_n,y_n)$. Apply Theorem~\ref{b:thm:summable} and Lemma~\ref{c:lem:products}.
\end{proof}

In the unordered setting the coupled problem is equivalent to a problem for a single map on $X$.

\begin{proposition}\label{c:prop:diagonal}
Under \eqref{c:eq:coupled}, if $(x,y)$ is a coupled fixed point and $d(x,y)$ is $C$-summable, then $x=y$. Hence, if every element of $E_+$ is $C$-summable, then the coupled fixed points of $F$ are exactly the pairs $(x,x)$ with $x$ a fixed point of $G(x)=F(x,x)$, and $G$ satisfies $d(Gx,Gy)\le C\,d(x,y)$.
\end{proposition}

\begin{proof}
Let $e=d(x,y)$. Then $e=d(F(x,y),F(y,x))\le A\,d(x,y)+B\,d(y,x)=Ce$, so $e\le C^ne\le\tau_n(e)\downarrow 0$ and $e=0$. The estimate for $G$ is \eqref{c:eq:coupled} with $(u,v)=(y,y)$ and $(x,y)$ replaced by $(x,x)$.
\end{proof}

Proposition~\ref{c:prop:diagonal} shows that, in the unordered setting, coupled fixed point theorems with operator coefficients contain no more than the corresponding theorem for $G$. In the ordered setting, the contraction is required only for comparable pairs, and the coupled formulation is genuinely needed.

Let $(X,\preceq)$ be a partially ordered set with an $E$-valued vector metric. A map $F$ has the \emph{mixed monotone property} if $F(x,y)$ is nondecreasing in $x$ and nonincreasing in $y$. The space $X$ is \emph{regular} if every nondecreasing convergent sequence $x_n\to x$ satisfies $x_n\preceq x$ for all $n$, and every nonincreasing convergent sequence $y_n\to y$ satisfies $y\preceq y_n$ for all $n$.

\begin{theorem}\label{c:thm:coupled-ordered}
Let $(X,\preceq,d)$ be complete, let $F$ be mixed monotone, and let $A,B$ be positive $\sigma$-order continuous operators such that \eqref{c:eq:coupled} holds for all $x\succeq u$, $y\preceq v$. Assume that $x_0\preceq F(x_0,y_0)$, $y_0\succeq F(y_0,x_0)$, that $e_0$ as in Theorem~\ref{c:thm:coupled} is $C$-summable, and that either $F$ is sequentially continuous or $X$ is regular. Then $F$ has a coupled fixed point $(x^*,y^*)$ with $d(x_n,x^*)+d(y_n,y^*)\le\tau_n(e_0)$.
\end{theorem}

\begin{proof}
By induction and mixed monotonicity, $(x_n)$ is nondecreasing and $(y_n)$ nonincreasing. Applying \eqref{c:eq:coupled} to the comparable pairs $(x_{n+1},y_{n+1})$, $(x_n,y_n)$ and $(y_n,x_n)$, $(y_{n+1},x_{n+1})$ gives, with $\delta_n=d(x_n,x_{n+1})+d(y_n,y_{n+1})$,
\[
\delta_{n+1}\le A\,d(x_{n+1},x_n)+B\,d(y_{n+1},y_n)+A\,d(y_n,y_{n+1})+B\,d(x_n,x_{n+1})=C\delta_n .
\]
Hence $\delta_n\le C^ne_0$, and as in the proof of Theorem~\ref{b:thm:summable}, $\sum_{j=n}^{n+p}\delta_j\le\tau_n(e_0)$; the sequences are Cauchy and converge to $x^*,y^*$ with $d(x_n,x^*)+d(y_n,y^*)\le\tau_n(e_0)$. If $F$ is continuous, then $x_{n+1}=F(x_n,y_n)\to F(x^*,y^*)$ and $y_{n+1}\to F(y^*,x^*)$, so $(x^*,y^*)$ is a coupled fixed point by uniqueness of limits. If $X$ is regular, then $x_n\preceq x^*$ and $y^*\preceq y_n$, and \eqref{c:eq:coupled} applies to $(x^*,y^*)$, $(x_n,y_n)$ and to $(y_n,x_n)$, $(y^*,x^*)$:
\[
d(F(x^*,y^*),x_{n+1})+d(F(y^*,x^*),y_{n+1})\le C\bigl(d(x^*,x_n)+d(y^*,y_n)\bigr)\le C\tau_n(e_0)=\tau_{n+1}(e_0)
\]
by Lemma~\ref{b:lem:tails}(iii). Hence $x_{n+1}\to F(x^*,y^*)$ and $y_{n+1}\to F(y^*,x^*)$.
\end{proof}

\begin{remark}\label{c:rem:coupled-scalar}
If $A=aI$ and $B=bI$ with $a+b<1$, then every element is $(C,a+b)$-tame, and by Theorem~\ref{b:thm:tame} the theorems above reduce to scalar contraction arguments for the extended metrics $\rho_u$ on $X^2$. This covers coupled conditions with scalar coefficients in vector metric spaces.
\end{remark}

In the ordered setting, coupled fixed points need not be diagonal, as the following simple example shows.

\begin{example}\label{c:ex:coupled}
Let $E=C^1[0,1)$, let $d_0$ be the $E$-valued vector metric on $\Lloc$ of Lemma~\ref{b:lem:Xd}, and let $X=\Lloc\times\{1,2\}$ with
\[
d\bigl((x,i),(y,j)\bigr)=d_0(x,y)+|i-j|\,\mathbf 1,\qquad (x,i)\preceq(y,j)\ \text{ if }i=j\text{ and }x\le y\text{ a.e.}
\]
In a Cauchy sequence the second coordinate is eventually constant, since otherwise every Cauchy bound would dominate $\mathbf 1$. So $X$ is complete, and it is regular, since monotone sequences that converge in $L^1[0,t]$ for every $t<1$ lie on one side of their limit. For $\varphi_1,\varphi_2\in\Lloc$ let
\[
F\bigl((x,i),(y,j)\bigr)=\bigl(\tfrac12s(x-y)+\varphi_i,\,i\bigr).
\]
This map is mixed monotone, and \eqref{c:eq:coupled} holds for $(x,i)\succeq(u,i)$ and $(y,j)\preceq(v,j)$ with $A=B$, $(Ag)(t)=\frac12tg(t)$. By Lemma~\ref{b:lem:A}, every element of $E_+$ is $(A+B)$-summable. For $g=(|\varphi_1|+|\varphi_2|)/(1-s)$, the points $x_0=(-g,1)$ and $y_0=(g,2)$ satisfy $x_0\preceq F(x_0,y_0)$ and $y_0\succeq F(y_0,x_0)$. So Theorem~\ref{c:thm:coupled-ordered} gives a coupled fixed point $(x^*,y^*)$ with $x^*\in\Lloc\times\{1\}$ and $y^*\in\Lloc\times\{2\}$; in particular, $x^*\ne y^*$. If $\varphi_1>0$ a.e., then $e_0(t)>0$ for all $t\in(0,1)$, and $e_0$ is not $(A+B,q)$-tame for any $q<1$ by Proposition~\ref{b:prop:notreducible}(i).

In general, if $x^*$ and $y^*$ are comparable and $d(x^*,y^*)$ is $(A+B)$-summable, then the argument of Proposition~\ref{c:prop:diagonal} gives $x^*=y^*$. So a non-diagonal coupled fixed point of this kind always consists of incomparable points.
\end{example}

We now turn to $k$-step recursions.

Let $k\ge 2$, $f\colon X^k\to X$, and $A_1,\dots,A_k$ positive operators on $E$ with
\begin{equation}\label{c:eq:presic}
d\bigl(f(x_1,\dots,x_k),f(x_2,\dots,x_{k+1})\bigr)\le\sum_{i=1}^kA_i\,d(x_i,x_{i+1})\qquad(x_1,\dots,x_{k+1}\in X).
\end{equation}
Put $S=\sum_iA_i$, $G(x)=f(x,\dots,x)$, and define the \emph{companion operator} $M$ on $E^k$ by
\[
M(v_1,\dots,v_k)=\Bigl(v_2,\dots,v_k,\sum_{i=1}^kA_iv_i\Bigr).
\]
The operator $M$ is positive, and it is $\sigma$-order continuous if all $A_i$ are. Given $x_1,\dots,x_k\in X$, let $x_{n+k}=f(x_n,\dots,x_{n+k-1})$, $d_n=d(x_n,x_{n+1})$ and $\Delta_n=(d_n,\dots,d_{n+k-1})\in E^k$.

\begin{lemma}\label{c:lem:presic-basic}
\begin{enumerate}[label=\textup{(\roman*)}]
\item $\Delta_{n+1}\le M\Delta_n$, hence $\Delta_n\le M^{n-1}\Delta_1$ and $d_n\le\pi_1(M^{n-1}\Delta_1)$, where $\pi_1$ is the first coordinate.
\item $d(Gx,Gy)\le S\,d(x,y)$ for all $x,y\in X$.
\item For $z\in X$ and $n\ge 1$, $d\bigl(x_{n+k},G(z)\bigr)\le\sum_{j=0}^{k-1}\Bigl(\sum_{i=1}^{k-j-1}A_i\,d_{n+j+i-1}+A_{k-j}\,d(x_{n+k-1},z)\Bigr)$.
\end{enumerate}
\end{lemma}

\begin{proof}
(i) The first $k-1$ coordinates of $\Delta_{n+1}$ and $M\Delta_n$ coincide, and by \eqref{c:eq:presic}
\[
d_{n+k}=d\bigl(f(x_n,\dots,x_{n+k-1}),f(x_{n+1},\dots,x_{n+k})\bigr)\le\sum_iA_id_{n+i-1}.
\]
Iterate using positivity of $M$.

(ii) For $j=0,\dots,k$ let $T'_j=(x,\dots,x,y,\dots,y)$ with $k-j$ entries $x$ followed by $j$ entries $y$. The $(k+1)$-tuple consisting of $k-j$ entries $x$ followed by $j+1$ entries $y$ has $T'_j$ as its first and $T'_{j+1}$ as its last $k$ entries, and its only nonzero consecutive distance is $d(x,y)$ in position $k-j$. So \eqref{c:eq:presic} gives $d(f(T'_j),f(T'_{j+1}))\le A_{k-j}\,d(x,y)$, and summing over $j$ yields $d(Gx,Gy)\le S\,d(x,y)$.

(iii) Let $T_j=(x_{n+j},\dots,x_{n+k-1},z,\dots,z)$ with $j$ entries $z$, $j=0,\dots,k$; so $f(T_0)=x_{n+k}$ and $f(T_k)=G(z)$. The $(k+1)$-tuple $(x_{n+j},\dots,x_{n+k-1},z,\dots,z)$ with $j+1$ entries $z$ has first $k$ entries $T_j$ and last $k$ entries $T_{j+1}$; its consecutive distances are $d_{n+j},\dots,d_{n+k-2}$, then $d(x_{n+k-1},z)$, then zeros. Apply \eqref{c:eq:presic} and sum over $j$.
\end{proof}

We use the following orbit hypothesis:
\begin{enumerate}
\item[(O)] there is a sequence $t_n\downarrow 0$ in $E$ with $\sum_{j=n}^{n+p}d_j\le t_n$ for all $n\ge 1$ and $p\ge 0$.
\end{enumerate}

It can be verified in two ways.

\begin{proposition}\label{c:prop:orbit}
Condition \textup{(O)} holds in each of the following cases:
\begin{enumerate}[label=\textup{(\alph*)}]
\item $\Delta_1$ is $M$-summable in $E^k$; then $t_n=\pi_1\tau_{n-1}(\Delta_1)$ works;
\item $E$ is Archimedean and there are $u\in E_+$ and $q\in(0,1)$ with $Su\le qu$ and $d_1,\dots,d_k\le u$; then $t_n=c\,\theta^nu$ works with $\theta=q^{1/k}$ and a constant $c$.
\end{enumerate}
\end{proposition}

\begin{proof}
(a) By Lemma~\ref{c:lem:presic-basic}(i), $\sum_{j=n}^{n+p}d_j\le\pi_1\sum_{j=n}^{n+p}M^{j-1}\Delta_1\le\pi_1\tau_{n-1}(\Delta_1)$, and $\pi_1\tau_{n-1}(\Delta_1)\downarrow 0$ because order in $E^k$ is coordinatewise. (b) is Proposition~\ref{c:prop:tame-companion} below: $\Delta_1\le\theta^{-(k-1)}U$, hence $d_n\le\pi_1(M^{n-1}\Delta_1)\le\theta^{n-k}u$; summing the geometric series and using that $E$ is Archimedean gives $t_n=\frac{\theta^{1-k}}{1-\theta}\theta^{n-1}u\downarrow 0$.
\end{proof}

Under the orbit hypothesis the recursion converges.

\begin{theorem}\label{c:thm:presic}
Let $X$ be complete, let $A_1,\dots,A_k$ be positive and $\sigma$-order continuous with \eqref{c:eq:presic}, and assume \textup{(O)}. Then $(x_n)$ converges to a fixed point $x^*$ of $G$, and $d(x_n,x^*)\le t_n$ for all $n$. If $y$ is a fixed point of $G$ and $d(x^*,y)$ is $S$-summable, then $y=x^*$. In particular, if every element of $E_+$ is $S$-summable and \textup{(O)} holds for all initial values, then all Pre\v{s}i\'c sequences converge to the same point, the unique fixed point of $G$.
\end{theorem}

\begin{proof}
By (O), $d(x_n,x_{n+p})\le t_n$, so $(x_n)$ is Cauchy and converges to some $x^*$; as in Theorem~\ref{b:thm:summable}, $d(x_n,x^*)\le t_n$. Also $d_{n+m}\le t_n$ for all $m\ge 0$. By Lemma~\ref{c:lem:presic-basic}(iii) with $z=x^*$, using $t_{n+k-1}\le t_n$,
\[
d\bigl(x_{n+k},G(x^*)\bigr)\le\sum_{j=0}^{k-1}\Bigl(\sum_{i=1}^{k-j-1}A_it_n+A_{k-j}t_n\Bigr)\le k\,S\,t_n .
\]
Since $S$ is $\sigma$-order continuous, $kSt_n\downarrow 0$, so $x_{n+k}\to G(x^*)$ and $G(x^*)=x^*$. For uniqueness, $e=d(x^*,y)=d(Gx^*,Gy)\le Se$ by Lemma~\ref{c:lem:presic-basic}(ii), so $e\le S^ne\le\tau_n(e)\downarrow 0$ and $e=0$.
\end{proof}

\begin{remark}
If (O) is obtained from Proposition~\ref{c:prop:orbit}(b), then the $\sigma$-order continuity of the $A_i$ can be dropped, since $St_n\le c\theta^nqu\downarrow 0$.
\end{remark}

Now let $(X,\preceq)$ be partially ordered. We say that \eqref{c:eq:presic} holds \emph{on chains} if it holds whenever $x_1\preceq x_2\preceq\dots\preceq x_{k+1}$, and $f$ is \emph{monotone} if it is nondecreasing in each variable.

\begin{theorem}\label{c:thm:presic-ordered}
Let $(X,\preceq,d)$ be complete and $f$ monotone, let \eqref{c:eq:presic} hold on chains with positive $\sigma$-order continuous $A_i$, and let $x_1\preceq x_2\preceq\dots\preceq x_k\preceq f(x_1,\dots,x_k)$. Assume \textup{(O)} and that $X$ is regular or $f$ is sequentially continuous. Then $(x_n)$ is nondecreasing and converges to a fixed point $x^*$ of $G$ with $d(x_n,x^*)\le t_n$. If $y$ is a fixed point of $G$ comparable with $x^*$ and $d(x^*,y)$ is $S$-summable, then $y=x^*$.
\end{theorem}

\begin{proof}
If $x_n\preceq\dots\preceq x_{n+k}$, then $x_{n+k+1}=f(x_{n+1},\dots,x_{n+k})\succeq f(x_n,\dots,x_{n+k-1})=x_{n+k}$ by monotonicity; so $(x_n)$ is nondecreasing, every window $(x_n,\dots,x_{n+k})$ is a chain, and Lemma~\ref{c:lem:presic-basic}(i) holds. As before, $x_n\to x^*$ with $d(x_n,x^*)\le t_n$. If $f$ is continuous, then $x_{n+k}\to f(x^*,\dots,x^*)$. If $X$ is regular, then $x_n\preceq x^*$, so the $(k+1)$-tuples used in the proof of Lemma~\ref{c:lem:presic-basic}(iii) with $z=x^*$ are chains, and the estimate of Theorem~\ref{c:thm:presic} applies. For uniqueness with $x^*\preceq y$ (the other case is symmetric), the tuples in the proof of Lemma~\ref{c:lem:presic-basic}(ii) with $x=x^*$ are chains.
\end{proof}

It remains to separate the scalarisable Pre\v{s}i\'c conditions from the genuinely vector-valued ones.

\begin{proposition}\label{c:prop:tame-companion}
Let $u\in E_+$ and $q\in(0,1)$ with $Su\le qu$, and let $\theta=q^{1/k}$. (If $Su\le 0$, any $q\in(0,1)$ may be used.) Then $U=(u,\theta u,\dots,\theta^{k-1}u)\in E^k$ satisfies $MU\le\theta U$. Consequently, every $\Delta\in(E^k)_+$ with coordinates dominated by $u$ is $(M,\theta)$-tame, and the orbit estimate of Lemma~\ref{c:lem:presic-basic}(i) becomes the scalar geometric estimate $\rho_U(\bar x_{n+1},\bar x_{n+2})\le\theta\,\rho_U(\bar x_n,\bar x_{n+1})$ for the windows $\bar x_n=(x_n,\dots,x_{n+k-1})\in X^k$, where $\rho_U$ is the gauge of the $E^k$-valued metric $D_{\mathrm{vec}}$; this is the argument of Theorem~\ref{b:thm:tame} along the orbit.
\end{proposition}

\begin{proof}
For $j<k$, $(MU)_j=U_{j+1}=\theta^ju=\theta U_j$. For the last coordinate, $\sum_iA_i\theta^{i-1}u\le\sum_iA_iu=Su\le qu=\theta\cdot\theta^{k-1}u$. If $\Delta_j\le u$ for all $j$, then $\Delta\le\theta^{-(k-1)}U$.
\end{proof}

In particular, the classical Pre\v{s}i\'c condition with scalar coefficients, $A_i=q_iI$ and $\sum_iq_i<1$, is scalarisable in every Archimedean value space. The following example shows that Theorem~\ref{c:thm:presic} reaches beyond this regime.

\begin{example}\label{c:ex:presic}
Let $E=C^1[0,1)$ with the pointwise order, $X=\Lloc$ and $d(x,y)(t)=\int_0^t(t-s)|x(s)-y(s)|\,ds$, as in Theorem~\ref{b:thm:example}; by Lemma~\ref{b:lem:Xd}, $X$ is complete. Fix $\alpha_1,\dots,\alpha_k\ge 0$ with $\sum_i\alpha_i=1$ and $\varphi\in X$, and let
\[
f(x_1,\dots,x_k)(s)=s\sum_{i=1}^k\alpha_ix_i(s)+\varphi(s).
\]
Since $s\le t$ in the integral, \eqref{c:eq:presic} holds with $A_i=\alpha_iA$, where $(Ag)(t)=tg(t)$, and these operators are positive and $\sigma$-order continuous by Lemma~\ref{b:lem:A}. Here $S=A$ and $G(x)=sx+\varphi$.

The companion operator acts pointwise: $(M\Delta)(t)=M_t\Delta(t)$, where $M_t$ is the $k\times k$ companion matrix with last row $(\alpha_1t,\dots,\alpha_kt)$. For $t<1$, the polynomial $\lambda^k-t\sum_i\alpha_i\lambda^{i-1}$ has no root with $|\lambda|\ge 1$, so the spectral radius of $M_t$ is less than $1$, $(I-M_t)^{-1}=\sum_nM_t^n\ge 0$ entrywise, and $t\mapsto(I-M_t)^{-1}$ is $C^1$ on $[0,1)$. Hence, for every $\Delta\in(E^k)_+$ the partial sums $\sum_{n\le N}M_t^n\Delta(t)$ increase pointwise to $(I-M_t)^{-1}\Delta(t)$, which lies in $E^k$ and is therefore the supremum by Lemma~\ref{b:lem:decr}. So every $\Delta_1$ is $M$-summable, and by Proposition~\ref{c:prop:orbit}(a) and Theorem~\ref{c:thm:presic} every Pre\v{s}i\'c sequence converges to $x^*=\varphi/(1-s)$, the unique fixed point of $G$.

On the other hand, an element $u\in E_+$ with $Su\le qu$, $q<1$, vanishes on $(q,1)$ by Proposition~\ref{b:prop:notreducible}. Thus Proposition~\ref{c:prop:orbit}(b) and Proposition~\ref{c:prop:tame-companion} apply only if $d_1,\dots,d_k$ vanish near $1$, which forces $x_1=\dots=x_{k+1}=x^*$; moreover, $E$ has no order unit. So the convergence of these recursions is not explained by any scalarisation.
\end{example}

\section{Nonlinear controls of \'Ciri\'c--Pre\v{s}i\'c type}\label{e:sec:nonlinear}

Pre\v{s}i\'c \cite{Pre65} assumed a linear control, a weighted sum of the distances $d(x_i,x_{i+1})$; \'Ciri\'c and Pre\v{s}i\'c \cite{CP07} replaced the sum by $\lambda<1$ times their maximum. We now treat
\begin{equation}\label{e:eq:CP}
d\bigl(f(x_1,\dots,x_k),f(x_2,\dots,x_{k+1})\bigr)\le\Phi\bigl(d(x_1,x_2),\dots,d(x_k,x_{k+1})\bigr)
\end{equation}
for a monotone map $\Phi\colon E_+^k\to E_+$, which contains the linear condition \eqref{c:eq:presic} as the case $\Phi(v)=\sum_iA_iv_i$.

The set $E_+^k$ carries the coordinatewise order, and $\pi_1$ denotes the first coordinate. A map $\Phi\colon E_+^k\to E_+$ is \emph{monotone} if $v\le v'$ implies $\Phi(v)\le\Phi(v')$. For $t\in E_+$ we write $\bar t=(t,\dots,t)\in E_+^k$ and $te_i$ for the vector with $t$ in position $i$ and $0$ elsewhere.

\begin{definition}\label{e:def:basic}
\begin{enumerate}[label=(\alph*)]
\item The map $\Phi$ is \emph{continuous at $0$} if $t_n\downarrow 0$ implies $\Phi(\bar t_n)\downarrow 0$; similarly for $\varphi\colon E_+\to E_+$.
\item For a monotone $\varphi\colon E_+\to E_+$, an element $w\in E_+$ is \emph{$\varphi$-summable} if the partial sums $\sum_{m<N}\varphi^m(w)$ have a supremum $\sigma_\varphi(w)$; then $\tau_m(w)=\sigma_\varphi(w)-\sum_{i<m}\varphi^i(w)$ satisfies $\tau_m(w)\downarrow 0$.
\item A monotone $\chi\colon E_+\to E_+$ is \emph{asymptotically null at $e$} if every lower bound of $\{\chi^n(e):n\in\N\}$ is $\le 0$.
\end{enumerate}
\end{definition}

If $\Phi$ is continuous at $0$, then $\Phi(0)=0$.

Let $f\colon X^k\to X$ satisfy \eqref{e:eq:CP}, let $G(x)=f(x,\dots,x)$, and for initial points $x_1,\dots,x_k$ let $x_{n+k}=f(x_n,\dots,x_{n+k-1})$, $d_n=d(x_n,x_{n+1})$ and $\Delta_n=(d_n,\dots,d_{n+k-1})\in E_+^k$. Let $M\colon E_+^k\to E_+^k$, $M(v)=(v_2,\dots,v_k,\Phi(v))$, be the \emph{companion map}; it is monotone.

\begin{lemma}\label{e:lem:chain}
\begin{enumerate}[label=\textup{(\roman*)}]
\item $\Delta_{n+1}\le M(\Delta_n)$, hence $\Delta_n\le M^{n-1}(\Delta_1)$ and $d_n\le\pi_1M^{n-1}(\Delta_1)$.
\item For $x,y\in X$ we have $d(Gx,Gy)\le\sum_{i=1}^k\Phi\bigl(d(x,y)e_i\bigr)$.
\item For $z\in X$ and $n\ge 1$, $d(x_{n+k},Gz)\le\sum_{j=0}^{k-1}\Phi\bigl(v^{(j)}\bigr)$, where
\[
v^{(j)}=\bigl(d_{n+j},\dots,d_{n+k-2},\,d(x_{n+k-1},z),\,0,\dots,0\bigr)\in E_+^k
\]
has $k-j-1$ leading entries $d_{n+j},\dots,d_{n+k-2}$.
\end{enumerate}
\end{lemma}

\begin{proof}
(i) The first $k-1$ coordinates agree, and $d_{n+k}\le\Phi(\Delta_n)$ by \eqref{e:eq:CP}; iterate using monotonicity of $M$.

(ii) For $j=0,\dots,k$ let $T'_j$ consist of $k-j$ entries $x$ followed by $j$ entries $y$. The $(k+1)$-tuple of $k-j$ entries $x$ followed by $j+1$ entries $y$ has first $k$ entries $T'_j$ and last $k$ entries $T'_{j+1}$, and its only nonzero consecutive distance is $d(x,y)$ in position $k-j$. Apply \eqref{e:eq:CP} and sum over $j$.

(iii) Let $T_j$ consist of $x_{n+j},\dots,x_{n+k-1}$ followed by $j$ entries $z$. The $(k+1)$-tuple consisting of $x_{n+j},\dots,x_{n+k-1}$ followed by $j+1$ entries $z$ has first $k$ entries $T_j$ and last $k$ entries $T_{j+1}$, and its consecutive distances form $v^{(j)}$. Since $f(T_0)=x_{n+k}$ and $f(T_k)=Gz$, summing gives the claim.
\end{proof}

We use the orbit condition
\begin{enumerate}
\item[(O)] there is $t_n\downarrow 0$ in $E$ with $\sum_{j=n}^{n+p}d_j\le t_n$ for all $n\ge 1$ and $p\ge 0$.
\end{enumerate}

It follows from summability along the companion map.

\begin{proposition}\label{e:prop:O}
Condition \textup{(O)} holds if the partial sums $\sum_{j<N}\pi_1M^j(\Delta_1)$ have a supremum $s$ in $E$; then $t_n=s-\sum_{j<n-1}\pi_1M^j(\Delta_1)$ works.
\end{proposition}

\begin{proof}
By Lemma~\ref{e:lem:chain}(i), $\sum_{j=n}^{n+p}d_j\le\sum_{j=n-1}^{n+p-1}\pi_1M^j(\Delta_1)\le t_n$, and $t_n\downarrow 0$ because the partial sums increase to $s$.
\end{proof}

The following theorem is the nonlinear counterpart of Theorem~\ref{c:thm:presic}.

\begin{theorem}\label{e:thm:general}
Let $X$ be complete and let $f$ satisfy \eqref{e:eq:CP} with $\Phi$ monotone and continuous at $0$. If \textup{(O)} holds for the initial points $x_1,\dots,x_k$, then $(x_n)$ converges to a fixed point $x^*$ of $G$, and $d(x_n,x^*)\le t_n$ for all $n$. If moreover $d(Gx,Gy)\le\chi(d(x,y))$ for a monotone $\chi$ that is asymptotically null at $d(x^*,y)$ whenever $y=Gy$, then $x^*$ is the unique fixed point of $G$.
\end{theorem}

\begin{proof}
By (O), $d(x_n,x_{n+p})\le t_n$, so $(x_n)$ is Cauchy and converges to some $x^*$, say $d(x_n,x^*)\le b_n\downarrow 0$. For $m\ge n$, $d(x_n,x^*)\le t_n+b_m$, so $d(x_n,x^*)\le t_n$. Also $d_{n+m}\le t_n$ for $m\ge 0$, and $d(x_{n+k-1},x^*)\le t_n$. Hence every $v^{(j)}$ in Lemma~\ref{e:lem:chain}(iii), with $z=x^*$, satisfies $v^{(j)}\le\bar t_n$, and
\[
d(x_{n+k},Gx^*)\le k\,\Phi(\bar t_n)\downarrow 0
\]
by continuity at $0$. So $x_{n+k}\to Gx^*$ and $Gx^*=x^*$. If $y=Gy$ and $e=d(x^*,y)$, then $e\le\chi(e)$, so $e\le\chi^n(e)$ for all $n$ by monotonicity, and $e\le 0$.
\end{proof}

By Lemma~\ref{e:lem:chain}(ii), one can always take $\chi(t)=\sum_i\Phi(te_i)$ in the uniqueness statement.

\begin{remark}\label{e:rem:linear}
For $\Phi(v)=\sum_iA_iv_i$ with positive $\sigma$-order continuous operators $A_i$, Theorem~\ref{e:thm:general} with Proposition~\ref{e:prop:O} is Theorem~\ref{c:thm:presic}; there $M$ is the linear companion operator and $\chi=\sum_iA_i$.
\end{remark}

For $k=1$ we obtain a fixed point theorem of Matkowski type.

\begin{corollary}[a vector Matkowski theorem]\label{e:cor:matkowski}
Let $X$ be complete, and let $T\colon X\to X$ satisfy $d(Tx,Ty)\le\varphi(d(x,y))$ for all $x,y\in X$, where $\varphi\colon E_+\to E_+$ is monotone and continuous at $0$. If $d(x_0,Tx_0)\le w$ for some $\varphi$-summable $w$, then $T^nx_0$ converges to a fixed point $x^*$, with $d(T^nx_0,x^*)\le\tau_n(w)$. If $\varphi$ is asymptotically null at every $d(x^*,y)$ with $y=Ty$, then $x^*$ is unique.
\end{corollary}

\begin{proof}
This is the case $k=1$: $\Phi=\varphi$, $M=\varphi$, and $d(T^nx_0,T^{n+1}x_0)\le\varphi^n(w)$ by monotonicity of $\varphi$. So (O) holds with $t_n=\tau_n(w)$, and $\chi=\varphi$.
\end{proof}

In the scalar case $E=\R$, Matkowski's theorem \cite{Mat75} requires only that $\varphi^n(t)\to 0$ for all $t>0$, which in general does not give summability. For vector metrics this weaker condition is not sufficient, even if $\varphi$ is linear.

\begin{example}\label{e:ex:c0}
Let $E=X=c_0$ with $d(x,y)=|x-y|$, and let $(Tx)(k)=(1-\frac1k)x(k)+\frac1k$ for $k\ge 1$. The space $X$ is complete, since Cauchy sequences converge in norm and the Cauchy bounds pass to the limit. We have $d(Tx,Ty)=\varphi(d(x,y))$ with $\varphi(w)(k)=(1-\frac1k)w(k)$, and $\varphi$ is positive, linear and $\sigma$-order continuous, with $\varphi^n(w)\downarrow 0$ for every $w\in E_+$. But a fixed point $x$ of $T$ would satisfy $x(k)=1$ for all $k$, and $T$ has no fixed point in $c_0$. So summability cannot be replaced by the condition $\varphi^n(w)\downarrow 0$ in Theorem~\ref{b:thm:summable} and Corollary~\ref{e:cor:matkowski}; see also Problem~\ref{e:prob:matkowski}.
\end{example}

We now specialise to controls that depend only on a common upper bound of the distances, as in the condition of \'Ciri\'c and Pre\v{s}i\'c.

\begin{definition}\label{e:def:maxtype}
The map $\Phi$ is of \emph{maximum type with control $\varphi$}, where $\varphi\colon E_+\to E_+$ is monotone, if $\Phi(v)\le\varphi(w)$ for all $v\in E_+^k$ and $w\in E_+$ with $v_i\le w$ for every $i$.
\end{definition}

In a vector lattice, $\Phi(v)=\varphi(v_1\vee\dots\vee v_k)$ is of maximum type with control $\varphi$; for $\varphi=\lambda I$ this is the \'Ciri\'c--Pre\v{s}i\'c control \cite{CP07,OC23}. In a pre-Riesz space without suprema, the definition only refers to common upper bounds.

\begin{lemma}[block lemma]\label{e:lem:block}
Let $\Phi$ be of maximum type with control $\varphi$, and let $w\in E_+$ satisfy $d_1,\dots,d_k\le w$ and $\varphi(w)\le w$. Then $d_n\le\varphi^m(w)$ whenever $mk<n\le(m+1)k$, $m\ge 0$.
\end{lemma}

\begin{proof}
Since $\varphi$ is monotone and $\varphi(w)\le w$, the iterates $\varphi^m(w)$ decrease. We argue by induction on $n$; the case $n\le k$ is the hypothesis. Let $mk<n\le(m+1)k$ with $m\ge 1$. The indices $n-k,\dots,n-1$ lie in blocks $m-1$ and $m$, so by induction $d_{n-k},\dots,d_{n-1}\le\varphi^{m-1}(w)$. By \eqref{e:eq:CP} and the maximum type, $d_n\le\Phi(\Delta_{n-k})\le\varphi(\varphi^{m-1}(w))=\varphi^m(w)$.
\end{proof}

The block lemma turns the hypotheses on $\varphi$ and $w$ into the orbit condition.

\begin{theorem}\label{e:thm:maxtype}
Let $X$ be complete and let $f$ satisfy \eqref{e:eq:CP} with $\Phi$ of maximum type with control $\varphi$, where $\varphi$ is continuous at $0$. Let $w\in E_+$ be $\varphi$-summable with $\varphi(w)\le w$ and $d_1,\dots,d_k\le w$. Then $(x_n)$ converges to a fixed point $x^*$ of $G$, and
\[
d(x_n,x^*)\le k\,\tau_{m(n)}(w),\qquad m(n)=\lceil n/k\rceil-1 .
\]
If moreover $d(Gx,Gy)\le\chi(d(x,y))$ with $\chi$ asymptotically null at $d(x^*,y)$ for fixed points $y$, then $x^*$ is unique; one may take $\chi=k\varphi$.
\end{theorem}

\begin{proof}
By Lemma~\ref{e:lem:block}, each block of $k$ consecutive indices from block $m$ on contributes at most $k\varphi^m(w)$, so $\sum_{j=n}^{n+p}d_j\le k\sum_{m\ge m(n)}\varphi^m(w)\le k\tau_{m(n)}(w)$ (for finite sums, then by passing to the supremum). Thus (O) holds with $t_n=k\tau_{m(n)}(w)$, which decreases to $0$ since $m(n)\to\infty$. The continuity of $\Phi$ at $0$ follows from $\Phi(\bar t)\le\varphi(t)$. Apply Theorem~\ref{e:thm:general}. Finally, $\Phi(te_i)\le\varphi(t)$, so $\sum_i\Phi(te_i)\le k\varphi(t)$.
\end{proof}

Note that Theorem~\ref{e:thm:maxtype} needs no spectral information about a companion operator: only the iterates of the single map $\varphi$ on the single element $w$ enter. Any common upper bound of $d_1,\dots,d_k$ may be used, e.g.\ $w=d_1+\dots+d_k$, provided $\varphi(w)\le w$.

For scalar constants the condition is again scalar. For $u\in E_+$ let $\rho_u(x,y)=\inf\{c\ge 0:d(x,y)\le cu\}\in[0,\infty]$. Since $E$ is Archimedean, $\rho_u$ is an extended metric and $d(x,y)\le\rho_u(x,y)u$ when $\rho_u(x,y)<\infty$ (Lemma~\ref{b:lem:rho}).

\begin{proposition}\label{e:prop:scalar}
Let $\Phi$ be of maximum type with control $\varphi=\lambda I$, $0\le\lambda<1$. Then for every $u\in E_+$,
\[
\rho_u\bigl(f(x_1,\dots,x_k),f(x_2,\dots,x_{k+1})\bigr)\le\lambda\max_i\rho_u(x_i,x_{i+1}),
\]
i.e.\ $f$ satisfies the classical \'Ciri\'c--Pre\v{s}i\'c condition \cite{CP07} on each component of the extended metric space $(X,\rho_u)$. If $d_1,\dots,d_k\le u$, then the whole orbit lies in one component $C$, and $f$ maps $C^k$ into $C$. If $X$ is complete for $d$-$\mathrm{ru}$-convergence, then $C$ is a complete metric space (Lemma~\ref{b:lem:rho}), so the conclusion of Theorem~\ref{e:thm:maxtype} follows from the scalar theorem of \cite{CP07}.
\end{proposition}

\begin{proof}
If $\rho_u(x_i,x_{i+1})<c$ for all $i$, then $d(x_i,x_{i+1})\le cu$, so the left-hand side of \eqref{e:eq:CP} is at most $\Phi\bigl(d(x_1,x_2),\dots,d(x_k,x_{k+1})\bigr)\le\lambda cu$, and hence $\rho_u\bigl(f(x_1,\dots,x_k),f(x_2,\dots,x_{k+1})\bigr)\le\lambda c$. If $d_1,\dots,d_k\le u$, then Lemma~\ref{e:lem:block} gives $d_n\le\lambda^{m(n)}u$, so all consecutive orbit distances, and hence all orbit distances, are finite for $\rho_u$. If $y_1,\dots,y_k\in C$, then $(y_1,\dots,y_k)$ is obtained from $(x_1,\dots,x_k)$ by the $k$ shifts $(z_1,\dots,z_k)\mapsto(z_2,\dots,z_k,y_j)$, $j=1,\dots,k$. By the inequality just proved, $f$ changes only by a finite distance in each step, so $f(y_1,\dots,y_k)$ lies in the component of $f(x_1,\dots,x_k)=x_{k+1}$, that is, in $C$.
\end{proof}

\begin{remark}\label{e:rem:group}
In a vector lattice, the ordered vectorial \'Ciri\'c--Pre\v{s}i\'c condition
\[
d\bigl(f(x_1,\dots,x_k),f(x_2,\dots,x_{k+1})\bigr)\le\lambda\bigvee_id(x_i,x_{i+1}),\qquad\lambda<1,
\]
is of maximum type with $\varphi=\lambda I$. By Proposition~\ref{e:prop:scalar} it implies, on the component of $w=d_1\vee\dots\vee d_k$, the scalar condition for $\rho_w$, so the vector-valued theorem reduces to the scalar one. The same reduction applies to the linear Pre\v{s}i\'c condition with scalar coefficients (Proposition~\ref{c:prop:tame-companion}). Vector-valued phenomena therefore require operator-valued or nonlinear controls; see Example~\ref{e:ex:vector}.
\end{remark}

Finally, we give the version for partially ordered spaces.

Let $(X,\preceq)$ be partially ordered. We say that \eqref{e:eq:CP} holds \emph{on chains} if it holds whenever $x_1\preceq\dots\preceq x_{k+1}$. The map $f$ is \emph{monotone} if it is nondecreasing in each variable, and the space $X$ is \emph{regular} if every nondecreasing convergent sequence lies below its limit.

\begin{theorem}\label{e:thm:ordered}
Let $X$ be complete and $f$ monotone, and let \eqref{e:eq:CP} hold on chains with $\Phi$ monotone and continuous at $0$. Let $x_1\preceq\dots\preceq x_k\preceq f(x_1,\dots,x_k)$ and assume \textup{(O)} (for controls of maximum type, for instance, via Lemma~\ref{e:lem:block} as in Theorem~\ref{e:thm:maxtype}). If $X$ is regular or $f$ is sequentially continuous, then $(x_n)$ is nondecreasing and converges to a fixed point $x^*$ of $G$, with $d(x_n,x^*)\le t_n$. A fixed point $y$ of $G$ comparable with $x^*$ equals $x^*$ if $\chi$ is asymptotically null at $d(x^*,y)$, where $\chi(t)=\sum_i\Phi(te_i)$.
\end{theorem}

\begin{proof}
By induction and monotonicity of $f$, $(x_n)$ is nondecreasing, so every window $(x_n,\dots,x_{n+k})$ is a chain, and Lemma~\ref{e:lem:chain}(i) holds. As in Theorem~\ref{e:thm:general}, $x_n\to x^*$ with $d(x_n,x^*)\le t_n$. If $f$ is continuous, then $x_{n+k}\to Gx^*$. If $X$ is regular, then $x_n\preceq x^*$, so the tuples in the proof of Lemma~\ref{e:lem:chain}(iii) with $z=x^*$ are chains, and the estimate of Theorem~\ref{e:thm:general} applies. For uniqueness with $x^*\preceq y$ (the other case is symmetric), the tuples in the proof of Lemma~\ref{e:lem:chain}(ii) are chains.
\end{proof}

\section{Examples for nonlinear controls}\label{e:sec:examples}

We illustrate the results of Section~\ref{e:sec:nonlinear} by three examples. No scalarisation applies to the first one.

\begin{example}[a genuinely vector-valued nonlinear recursion]\label{e:ex:vector}
Let $E=C^1[0,1)$ with the pointwise order, $X=\Lloc$ and $d(x,y)(t)=\int_0^t(t-s)|x(s)-y(s)|\,ds$. The space $E$ is an Archimedean pre-Riesz space without order unit, and $X$ is complete (Lemmas~\ref{b:lem:E} and~\ref{b:lem:Xd}). Fix $\alpha_1,\dots,\alpha_k\ge 0$ with $\sum_i\alpha_i=1$, a $1$-Lipschitz function $h\colon\R\to\R$ (e.g.\ $h=\arctan$ or $h(y)=\max\{y,0\}$) and $\eta\in X$, and let
\[
f(x_1,\dots,x_k)(s)=s\,h\Bigl(\sum_{i=1}^k\alpha_ix_i(s)\Bigr)+\eta(s).
\]
Since $s\le t$ in the integral and $h$ is $1$-Lipschitz,
\[
d\bigl(f(x_1,\dots,x_k),f(x_2,\dots,x_{k+1})\bigr)(t)\le t\sum_i\alpha_i\,d(x_i,x_{i+1})(t).
\]
So \eqref{e:eq:CP} holds with $\Phi(v)=t\sum_i\alpha_iv_i$, which is of maximum type with control $\varphi(w)=tw$. The map $\varphi$ is positive and $\sigma$-order continuous, every $w\in E_+$ satisfies $\varphi(w)\le w$, and every $w$ is $\varphi$-summable with $\sigma_\varphi(w)=w/(1-t)$ (Lemma~\ref{b:lem:A}). By Theorem~\ref{e:thm:maxtype} with $w=d_1+\dots+d_k$, every orbit converges, for every choice of initial points, to the solution $x^*$ of
\[
x^*(s)=s\,h\bigl(x^*(s)\bigr)+\eta(s),
\]
which exists pointwise because $y\mapsto sh(y)+\eta(s)$ is an $s$-contraction for $s<1$. Moreover,
\[
d(x_n,x^*)(t)\le\frac{k\,t^{m(n)}}{1-t}\sum_{i=1}^kd(x_i,x_{i+1})(t).
\]
For uniqueness, note that $d(Gx,Gy)\le t\,d(x,y)$, and $t^ne\downarrow 0$ for every $e\in E_+$ (Lemma~\ref{b:lem:decr}).

No scalarisation in the sense of Proposition~\ref{e:prop:scalar} applies. If $\Phi(\bar w')\le\lambda w'$ held for some $\lambda<1$ and all multiples $w'$ of some $u\ne 0$, then $tu\le\lambda u$, so $u=0$ on $(\lambda,1)$. To apply it to the orbit one needs $u\ge d_1,\dots,d_k$, hence $d(x_i,x_{i+1})=0$ on $(\lambda,1)$. Since $d(x,y)(t)=0$ forces $x=y$ a.e.\ on $[0,t)$, this gives $x_1=\dots=x_{k+1}$, i.e.\ $x_1=Gx_1$: the orbit is constant from the start. Corollary~\ref{b:cor:banach-red} does not apply either, since $E$ has no order unit.
\end{example}

In a vector lattice with a scalar constant, the theorem reduces to its classical counterpart.

\begin{example}[scalar control in a vector lattice]\label{e:ex:scalar}
Let $E$ be an Archimedean vector lattice and suppose
\[
d\bigl(f(x_1,\dots,x_k),f(x_2,\dots,x_{k+1})\bigr)\le\lambda\bigvee_id(x_i,x_{i+1}),\qquad\lambda<1.
\] With $w=d_1\vee\dots\vee d_k$, Lemma~\ref{e:lem:block} gives $d_n\le\lambda^{m(n)}w$, and Theorem~\ref{e:thm:maxtype} applies with $\tau_m(w)=\lambda^mw/(1-\lambda)$. By Proposition~\ref{e:prop:scalar}, the result is the scalar \'Ciri\'c--Pre\v{s}i\'c theorem for $\rho_w$.
\end{example}

Genuinely nonlinear controls arise as superposition operators.

\begin{example}[a nonlinear control]\label{e:ex:nonlinear}
Let $E=\R^S$ or $E=L^0(\mu)$ with $\sigma$-finite $\mu$, and let $X=E$ with $d(x,y)=|x-y|$; since $E$ is Dedekind complete, $X$ is complete. Let $\theta(r)=r/(1+\sqrt r)^2$ for $r\ge 0$. Since $\theta'(r)=(1+\sqrt r)^{-3}$ for $r>0$, $\theta$ is increasing and concave with $\theta(0)=0$. Hence $\theta$ is subadditive, and $|\theta(r)-\theta(r')|\le\theta(|r-r'|)$ for all $r,r'\ge 0$. Moreover, $\theta(r)^{-1/2}=r^{-1/2}+1$ for $r>0$, so the iterates of $\theta$ are
\[
\theta^m(r)=\frac r{(1+m\sqrt r)^2},\qquad\text{and}\qquad\sum_{m\ge 0}\theta^m(r)\le r+\sum_{m\ge 1}\frac1{m^2}<\infty .
\]
The map $\varphi(w)=\theta\circ w$ on $E_+$ is monotone and continuous at $0$, it satisfies $\varphi(w)\le w$, and every $w\in E_+$ is $\varphi$-summable. For $\eta\in E$ let
\[
f(x_1,\dots,x_k)=\theta\circ\bigl(|x_1|\vee\dots\vee|x_k|\bigr)+\eta .
\]
Since the elements $|x_1|\vee\dots\vee|x_k|$ and $|x_2|\vee\dots\vee|x_{k+1}|$ differ in absolute value by at most $\bigvee_i|x_i-x_{i+1}|$, condition \eqref{e:eq:CP} holds with $\Phi(v)=\theta\circ(v_1\vee\dots\vee v_k)$, which is of maximum type with control $\varphi$. By Theorem~\ref{e:thm:maxtype}, for all initial points the recursion $x_{n+k}=f(x_n,\dots,x_{n+k-1})$ converges to a solution of $x^*=\theta\circ|x^*|+\eta$. The solution is unique, since $d(Gx,Gy)\le\varphi(d(x,y))$ and $\varphi^n(w)\downarrow 0$ for all $w\in E_+$.

The control $\varphi$ is not covered by the linear theory. Let $A$ be a positive linear operator on $E$ with $\varphi(w)\le Aw$ for all $w\in E_+$. For $u\in E_+$ and $n\in\N$ we get $n^2\varphi(u/n^2)\le Au$, and since $n^2\theta(r/n^2)=r/(1+\sqrt r/n)^2$ increases to $r$, it follows that $u\le Au$. Hence $u\le A^mu$ for all $m$, and no $u\ne 0$ is $A$-summable. In the same way, $\varphi(cu)\le\lambda cu$ for some $\lambda<1$ and all $c>0$ implies $u=0$, so Proposition~\ref{e:prop:scalar} does not apply either.
\end{example}

\section{Open problems}\label{sec:open}

The first problem asks how far Matkowski's theorem extends to vector metrics.

\begin{problem}\label{e:prob:matkowski}
By Example~\ref{e:ex:c0}, the condition that $\varphi^n(w)\downarrow 0$ for all $w\in E_+$ does not suffice in Corollary~\ref{e:cor:matkowski} for $E=c_0$. For which Archimedean pre-Riesz spaces $E$ does it suffice? That is, for which $E$ does every map $T$ with $d(Tx,Ty)\le\varphi(d(x,y))$, where $\varphi$ is monotone and $\varphi^n(w)\downarrow 0$ for all $w\in E_+$, have a fixed point in every complete $E$-valued vector metric space?
\end{problem}

Our methods should also apply to further coupled conditions.

\begin{problem}
Combine Theorem~\ref{e:thm:maxtype} with the coupled and $k$-tupled conditions of \cite{CO24}, and identify for each the scalarisable regime in the sense of Proposition~\ref{e:prop:scalar}.
\end{problem}


\begin{thebibliography}{99}
\bibitem{AC11} I. Altun, C. \c{C}evik, Some common fixed point theorems in vector metric spaces, \emph{Filomat} \textbf{25} (2011), 105--113.
\bibitem{Ber04} V. Berinde, Approximating fixed points of weak contractions using the Picard iteration, \emph{Nonlinear Anal. Forum} \textbf{9} (2004), 43--53.
\bibitem{BL06} T.\,G. Bhaskar, V. Lakshmikantham, Fixed point theorems in partially ordered metric spaces and applications, \emph{Nonlinear Anal.} \textbf{65} (2006), 1379--1393.
\bibitem{VC1} C. \c{C}evik, Vector metrics with values in pre-Riesz spaces I: transfer of order convergence along vector lattice covers, preprint, arXiv:2611.12376 (2026).
\bibitem{CA09} C. \c{C}evik, I. Altun, Vector metric spaces and some properties, \emph{Topol. Methods Nonlinear Anal.} \textbf{34} (2009), 375--382.
\bibitem{CO24} C. \c{C}evik, \c{C}.\,C. \"Ozeken, Coupled fixed point results for new classes of functions on ordered vector metric space, \emph{Acta Math. Hungar.} \textbf{172} (2024), 1--18.
\bibitem{Cir74} Lj.\,B. \'Ciri\'c, A generalization of Banach's contraction principle, \emph{Proc. Amer. Math. Soc.} \textbf{45} (1974), 267--273.
\bibitem{CP07} Lj.\,B. \'Ciri\'c, S.\,B. Pre\v{s}i\'c, On Pre\v{s}i\'c type generalization of the Banach contraction mapping principle, \emph{Acta Math. Univ. Comenian.} \textbf{76} (2007), 143--147.
\bibitem{CR14} M. Cvetkovi\'c, V. Rako\v{c}evi\'c, Quasi-contraction of Perov type, \emph{Appl. Math. Comput.} \textbf{237} (2014), 712--722.
\bibitem{DM68} J.\,B. Diaz, B. Margolis, A fixed point theorem of the alternative, for contractions on a generalized complete metric space, \emph{Bull. Amer. Math. Soc.} \textbf{74} (1968), 305--309.
\bibitem{Du10} W.-S. Du, A note on cone metric fixed point theory and its equivalence, \emph{Nonlinear Anal.} \textbf{72} (2010), 2259--2261.
\bibitem{HZ07} L.-G. Huang, X. Zhang, Cone metric spaces and fixed point theorems of contractive mappings, \emph{J. Math. Anal. Appl.} \textbf{332} (2007), 1468--1476.
\bibitem{KRR11} Z. Kadelburg, S. Radenovi\'c, V. Rako\v{c}evi\'c, A note on the equivalence of some metric and cone metric fixed point results, \emph{Appl. Math. Lett.} \textbf{24} (2011), 370--374.
\bibitem{KvG19} A. Kalauch, O. van Gaans, \emph{Pre-Riesz Spaces}, De Gruyter Expositions in Mathematics 66, De Gruyter, Berlin, 2019.
\bibitem{Kha10} M.\,A. Khamsi, Remarks on cone metric spaces and fixed point theorems of contractive mappings, \emph{Fixed Point Theory Appl.} \textbf{2010} (2010), Article ID~315398.
\bibitem{Mat75} J. Matkowski, Integrable solutions of functional equations, \emph{Dissertationes Math.} \textbf{127} (1975).
\bibitem{NR05} J.\,J. Nieto, R. Rodr\'iguez-L\'opez, Contractive mapping theorems in partially ordered sets and applications to ordinary differential equations, \emph{Order} \textbf{22} (2005), 223--239.
\bibitem{OC21a} \c{C}.\,C. \"Ozeken, C. \c{C}evik, Pre\v{s}i\'c type operators on ordered vector metric spaces, \emph{J. Sci. Arts} \textbf{21} (2021), 935--942.
\bibitem{OC21b} \c{C}.\,C. \"Ozeken, C. \c{C}evik, Ordered vectorial quasi and almost contractions on ordered vector metric spaces, \emph{Mathematics} \textbf{9} (2021), no.~19.
\bibitem{OC23} \c{C}.\,C. \"Ozeken, C. \c{C}evik, On some fixed point theorems for ordered vectorial \'Ciri\'c--Pre\v{s}i\'c type contractions, \emph{J. Anal.} \textbf{31} (2023), 1101--1111.
\bibitem{Per64} A.\,I. Perov, On the Cauchy problem for a system of ordinary differential equations, \emph{Pribl. Metod. Re\v{s}en. Differencial. Uravnen.} \textbf{2} (1964), 115--134 (in Russian).
\bibitem{Pre65} S.\,B. Pre\v{s}i\'c, Sur une classe d'in\'equations aux diff\'erences finies et sur la convergence de certaines suites, \emph{Publ. Inst. Math. (Beograd) (N.S.)} \textbf{5(19)} (1965), 75--78.
\bibitem{RR04} A.\,C.\,M. Ran, M.\,C.\,B. Reurings, A fixed point theorem in partially ordered sets and some applications to matrix equations, \emph{Proc. Amer. Math. Soc.} \textbf{132} (2004), 1435--1443.
\bibitem{SKAR13} B. Samet, E. Karap\i nar, H. Aydi, V. \'Cojba\v{s}i\'c Raji\'c, Discussion on some coupled fixed point theorems, \emph{Fixed Point Theory Appl.} \textbf{2013} (2013), 50.
\bibitem{vH93} M. van Haandel, \emph{Completions in Riesz Space Theory}, PhD thesis, University of Nijmegen, 1993.
\bibitem{Zab97} P.\,P. Zabrejko, $K$-metric and $K$-normed linear spaces: survey, \emph{Collect. Math.} \textbf{48} (1997), 825--859.
\end{thebibliography}
\end{document}